\documentclass[11pt]{article}
\usepackage[margin=1in]{geometry}
\usepackage{fix-cm}
\usepackage{graphicx,tikz,tabularx,placeins,needspace}
\usepackage{amsmath,amssymb,bm,booktabs}
\usepackage{xcolor}
\usepackage[amsmath,thmmarks]{ntheorem}
\newtheorem{theorem}{Theorem}[section]
\newtheorem{lemma}[theorem]{Lemma}
\newtheorem{proposition}[theorem]{Proposition}
\newtheorem{corollary}[theorem]{Corollary}
\theorembodyfont{\normalfont}
\newtheorem{definition}[theorem]{Definition}
{
  \theoremstyle{nonumberplain}
  \theoremheaderfont{\bfseries}
  \theorembodyfont{\normalfont}
  \newtheorem{remark}{Remark.}
}
{
  \theoremstyle{nonumberplain}
  \theoremheaderfont{\bfseries}
  \theorembodyfont{\normalfont}
  \theoremsymbol{\mbox{$\Box$}}
  \newtheorem{proof}{Proof.}
}

\newcommand{\R}{\mathbb R}
\newcommand{\Nzero}{\mathbb N_0}
\renewcommand{\P}{\mathbb P}
\newcommand{\fnn}{\mathrm{NN}}
\newcommand{\PP}{\mathrm{PP}}
\newcommand{\CPP}{\mathrm{CPP}}
\newcommand{\relu}{\mathrm{ReLU}}
\newcommand{\relint}{\operatorname{relint}}
\numberwithin{equation}{section}
\makeatletter
\newcommand{\numberthis}{\ifmeasuring@\else\stepcounter{equation}\fi\tag{\theequation}}
\makeatother
\usepackage[backend=biber,style=numeric,sorting=none,giveninits=true]{biblatex}
\DeclareFieldFormat[misc]{note}{#1}
\DeclareFieldFormat{postnote}{#1}
\DeclareFieldFormat{multipostnote}{#1}
\DeclareFieldFormat{pages}{#1}
\usepackage[colorlinks=true,allcolors=blue,pdfusetitle]{hyperref}
\hypersetup{pdfauthor={Jun Hu and Shengyang Xu}}
\title{Exact Neural Representation of Piecewise Polynomials:\texorpdfstring{\\}{ }Optimal Depth and Function Spaces\texorpdfstring{\thanks{\textbf{Funding.} The first author was supported by the National Natural Science Foundation of China under Grant No.~12288101.}}{}}
\author{Jun Hu\footnote{School of Mathematical Sciences, Peking University, Beijing 100871, China, and Chongqing Research Institute of Big Data, Peking University, Chongqing 401329, China (hujun@math.pku.edu.cn).} , Shengyang Xu\footnote{School of Mathematical Sciences, Peking University, Beijing 100871, China (xushengyang0429@stu.pku.edu.cn).}}
\date{}

\begin{document}
\maketitle
\begin{abstract}
We determine the optimal depth of multilayer perceptrons (MLPs) for exact representation of piecewise polynomials on finite polyhedral partitions. We consider both $\mathbb R^d$ and the closure of a bounded simply connected polyhedral domain. With activations $\mathrm{ReLU},\ldots,\mathrm{ReLU}^k$ for $k\ge1$, the minimum number of hidden layers to represent all continuous piecewise polynomials of degree at most $k$ is $\min\{d,k+1,3\}$ on either domain. We also consider the representation of discontinuous piecewise polynomials by networks with the additional threshold activation $\mathrm{ReLU}^0$. For $d,k\ge2$, the optimal depth for the full class of piecewise polynomials of degree at most $k$ on $\mathbb R^d$ is two when $k\ge d$ and three when $k<d$. Building on our representation results, we identify the space of continuous piecewise polynomials of degree at most $k$ on either domain as the exact output space of a family of MLPs with prescribed layer activations. These networks use ReLU in the first two hidden layers and $\mathrm{ReLU}^k$ in the third. Adding $\mathrm{ReLU}^0$ in the preceding hidden layers yields the full space of piecewise polynomials of degree at most $k$ on bounded domains, but a proper subspace on $\mathbb R^d$ for $d\ge2$. For these prescribed layer activations, the output spaces stabilize by depth three.
\end{abstract}

\section{Introduction}
On $\R^d$, ReLU networks realize exactly the continuous piecewise affine functions on finite polyhedral partitions. Arora et al.~\cite[Theorem~2.1]{Arora2018} showed that every such function can be represented with at most $\lceil\log_2(d+1)\rceil$ hidden layers. He et al.~\cite[Corollary~4.1]{HeLiXuZheng2020} proved that this bound is optimal in dimensions two and three. Hertrich et al.~\cite{HertrichEtAl2023} conjectured that the logarithmic bound is optimal in every dimension. Bakaev et al.~\cite{BakaevEtAl2026} disproved this conjecture by constructing a two-hidden-layer representation of the maximum of five inputs. More recently, Brunck et al.~\cite[Theorem~1]{BrunckEtAl2026} proved that two hidden layers suffice in every dimension.

Rectified powers of ReLU extend exact representation to higher polynomial degrees. They represent multivariate polynomials exactly \cite{LiTangYu2020,LiTangYu2020PowerNet}. He, Mao, and Xu~\cite{HeMaoXu2024} give constructive polynomial representations using a fixed ReLU power, with bounds on the number and magnitude of the parameters. Combining ReLU with $\relu^2$ gives exact representations of higher-order Lagrange finite element functions on simplicial meshes \cite{HeXu2024,OpschoorSchwab2024}.

To include discontinuous piecewise polynomials, one can supplement the positive powers with the threshold activation $\relu^0$. Khalife, Cheng, and Basu~\cite[Theorem~1]{KhalifeChengBasu2024} showed that two hidden layers of threshold units suffice to represent every piecewise constant function on a finite polyhedral partition. On prescribed simplicial meshes, Longo et al.~\cite{LongoEtAl2023} construct network spaces linearly isomorphic to lowest-order finite element spaces, using threshold activations to capture discontinuities. Jin~\cite[Theorem~1]{Jin2026} obtained weak representations of continuous and discontinuous piecewise affine functions on polytopal meshes by two-hidden-layer ReLU networks, with agreement away from arbitrarily thin neighborhoods of the mesh skeleton. Hu, Jin, and Xu~\cite[Theorem~8]{HuJinXu2026} give pointwise two-hidden-layer representations of piecewise polynomial finite element functions on prescribed simplicial meshes of bounded domains. Their construction combines threshold and rectified power activations.

These results motivate two questions when the polyhedral partition may vary with the target. How many hidden layers suffice to represent every piecewise polynomial of a given degree? Which choices of layer activations make the space of network outputs equal to the target function space? Representing every target function does not by itself identify the network's full output space. A network using ReLU and its square can compute $(x,y)\mapsto\max\{0,y-x^2\}$. The interface between its polynomial regions is nonpolyhedral (see \eqref{eq:parabola}).

We address these questions for MLPs on $D=\R^d$ or $D=\overline\Omega$, where $\Omega$ is a bounded simply connected polyhedral domain. We write $\PP_k(D)$ for the space of piecewise polynomials of total degree at most $k$ on finite polyhedral partitions of $D$, and $\CPP_k(D)$ for its continuous subspace. The partition and finite network width may depend on the target. Representation is pointwise, including independently prescribed values on lower-dimensional cells for $\PP_k(D)$. Depth always counts hidden layers.

Our main results are as follows.
\begin{enumerate}
\item \textbf{Optimal hidden depth.} For $k\ge1$, we allow the activations $\relu,\ldots,\relu^k$ in every hidden layer. The minimum depth sufficient to represent every function in $\CPP_k(D)$ is $\min\{d,k+1,3\}$ on either domain. Adding the threshold activation $\relu^0(t)=\mathbf1_{\{t>0\}}$ makes two hidden layers sufficient for $\PP_k(\overline\Omega)$. On $\R^d$ with $d,k\ge2$, the optimal depth for $\PP_k(\R^d)$ is two when $k\ge d$ and three when $k<d$. Theorem~\ref{thm:depth} gives the complete depth classification.
\item \textbf{Exact output spaces.} For $d\ge2$ and $k\ge1$, we use these representation results to identify the exact output spaces of two families of MLPs. Both use only $\relu^k$ in the last hidden layer. In the first family, every preceding hidden layer uses ReLU alone. At depth three, the output space is exactly $\CPP_k(D)$. In the second family, $\relu^0$ is also available in every preceding hidden layer. On bounded domains, this family realizes exactly $\PP_k(\overline\Omega)$ with two hidden layers. On $\R^d$, the output space at depth three is the proper subspace $\mathcal S_{d,k}$ in \eqref{eq:stable-higher-degree-space}. It consists of sums $g+r$, where $g\in\CPP_k(\R^d)$ and $r\in\PP_k(\R^d)$ has growth $O((1+\|\bm x\|_\infty)^{k-1})$. Within each family, every function realizable at any depth can be represented with at most three hidden layers (Theorems~\ref{thm:exact-classes} and~\ref{thm:fixed-final-depth}).
\item \textbf{Width bounds on simplicial meshes.} Let $\mathcal T$ be a prescribed simplicial mesh of a bounded convex polyhedral domain in $\R^d$. For $d,k\ge1$, the three-layer architecture in \eqref{eq:mesh-cpp-representation} represents every function in $V_k(\mathcal T)$ with shared hidden layers and $O_{d,\Delta}\bigl(\dim V_k(\mathcal T)\bigr)$ nonzero parameters. Here $V_k(\mathcal T)$ is the degree-$k$ Lagrange finite element space and $\Delta$ is the maximum number of elements incident to a vertex. Proposition~\ref{prop:mesh-widths} gives explicit bounds for each hidden layer.
\end{enumerate}

The paper is organized as follows. Section~\ref{sec:preliminaries} introduces the basic notation and network models. Section~\ref{sec:main-results} presents the optimal depth classification. Section~\ref{sec:space-proofs} characterizes the output spaces for prescribed layer activations, determines when they stabilize, and gives width bounds on prescribed simplicial meshes. Sections~\ref{sec:proofs}--\ref{sec:step-thresholds} establish the upper and lower depth bounds. Appendices~\ref{app:max-power}--\ref{app:fixed-final-depth} contain the proofs deferred from the main text.

\Needspace{6\baselineskip}
\section{Preliminaries}\label{sec:models}\label{sec:preliminaries}
\subsection{Polyhedra and partitions}
Fix an integer $d\ge1$. A polyhedron in $\R^d$ is the intersection of finitely many closed affine half-spaces. We allow the intersection of an empty family, which gives $\R^d$. For a nonempty polyhedron $P$, let $\operatorname{aff}P$ be its affine hull and $\relint P$ its interior in $\operatorname{aff}P$. We call $Q=\relint P$ a cell. Thus $\overline Q=P$, and cells can have any dimension from $0$ to $d$.

Choose affine equations $e_j=0$ for the affine hull of $P$ and affine inequalities $\ell_i\ge0$ defining $P$ within that hull. After discarding inequalities that vanish throughout $P$, the cell is given by
\begin{align*}
 Q=\{\bm x\in\R^d: e_j(\bm x)=0\ \text{for all }j,\quad
                         \ell_i(\bm x)>0\ \text{for all }i\}.
 \numberthis\label{eq:polyhedral-cell}
\end{align*}
Either list of conditions may be empty. A polyhedral partition of a set $D$ is a finite family of disjoint cells with union $D$.

We also use partitions obtained from polyhedral complexes \cite{Ziegler1995}. The nonempty faces of a polyhedron $P$ are $P$ itself and its nonempty intersections with supporting hyperplanes. A facet is a face of dimension $\dim P-1$. A polyhedral complex contains every nonempty face of each of its polyhedra. Any two of its polyhedra meet in a common face or are disjoint. For a finite complex, the relative interiors of its polyhedra form a polyhedral partition of their union.

\subsection{Piecewise polynomial spaces}
For $k\in\Nzero=\{0,1,2,\ldots\}$, let $\P_k(\R^m)$ be the space of real polynomials in $m$ variables of total degree at most $k$. Throughout the paper, $D$ is either $\R^d$ or $\overline\Omega$, where $\Omega$ is a nonempty bounded simply connected open polyhedral set. We allow nonconvex domains.

\begin{definition}[Piecewise polynomial spaces]\label{def:pp-spaces}
For either domain $D$, let $\mathcal P$ range over its finite polyhedral partitions. Set
\begin{align*}
 \PP_k(D)&=\bigcup_{\mathcal P}
 \{f:D\to\R:\ f|_Q\in\P_k(\R^d)|_Q,\ \forall Q\in\mathcal P\},\\
 \CPP_k(D)&=\PP_k(D)\cap C(D).\numberthis\label{eq:pp-spaces}
\end{align*}
For $\PP_k(D)$, this definition also specifies the values on every lower-dimensional cell.
\end{definition}

On $\R^d$, the cell indicators $\mathbf1_Q$ give
\begin{align*}
 \PP_k(\R^d)=\operatorname{span}
 \bigl\{p\,\mathbf1_Q : p\in\P_k(\R^d),\;
        Q\ \text{a cell in }\R^d\bigr\}.\numberthis\label{eq:pp-cell-decomposition}
\end{align*}
Indeed, on a polyhedral partition $\mathcal P$ for $f\in\PP_k(\R^d)$, choose $p_Q\in\P_k(\R^d)$ with $p_Q|_Q=f|_Q$ for each $Q\in\mathcal P$. Then $f=\sum_{Q\in\mathcal P}p_Q\,\mathbf1_Q$ pointwise, and hence $\PP_k(\R^d)$ is included in the right-hand side of \eqref{eq:pp-cell-decomposition}. The reverse inclusion follows by taking a common polyhedral refinement for the finitely many indicators in each sum.

\begin{lemma}[Extension and restriction]\label{lem:restriction}
Let $k\ge0$ and $X\in\{\PP,\CPP\}$. Then
	\begin{align*}
	X_k(\overline\Omega)=X_k(\R^d)|_{\overline\Omega}
	=\{f|_{\overline\Omega}:f\in X_k(\R^d)\}.\numberthis\label{eq:extension-restriction}
\end{align*}
\end{lemma}

\begin{proof}
For $f\in X_k(\R^d)$, intersecting the cells of a partition for $f$ with those of a polyhedral partition of $\overline\Omega$ gives $f|_{\overline\Omega}\in X_k(\overline\Omega)$. Thus we only need to prove that for any $f\in X_k(\overline\Omega)$ there is an extension $F\in X_k(\R^d)$ satisfying $F|_{\overline\Omega}=f$.

For $X=\PP$, extend $f$ by zero with a finite polyhedral partition of $\R^d\setminus\overline\Omega$. For $X=\CPP$ and $k=0$, $f$ is constant by connectedness and we use the constant extension.

For $X=\CPP$ and $k\ge1$, take a closed box $B$ with $\overline\Omega\subseteq\operatorname{int}B$. Choose a polyhedral partition for $f$ and cut $B$ along all the hyperplanes in the cell descriptions \eqref{eq:polyhedral-cell}. Triangulate the resulting polyhedral complex. This triangulation refines the partition on $\overline\Omega$. By continuity, $f$ agrees with a polynomial of degree at most $k$ on each closed simplex in $\overline\Omega$. Prescribe $f$ on $\overline\Omega$ and zero on $\partial B$. The Lagrange-space decomposition in \cite[\S~4--5]{ArnoldFalkWinther2009} extends these data from the subcomplex $\overline\Omega\cup\partial B$ to $B$ by extending the terms indexed by its faces. This preserves continuity and the degree bound $k$. Extending by zero outside $B$ gives the desired function in $\CPP_k(\R^d)$.
\end{proof}

\subsection{Network architecture}
Set $\varrho_0(t)=\relu^0(t)=\mathbf1_{\{t>0\}}$ and $\varrho_r(t)=\relu^r(t)=(\max\{0,t\})^r$ for $r\ge1$.

\begin{definition}[Prescribed layer activations]\label{def:structured}
Let $L\in\Nzero$ be the number of hidden layers. For each hidden layer, choose a finite nonempty set of activations $\mathcal A_j\subseteq\{\varrho_i:i\in\Nzero\}$. Write $\mathrm{MLP}(\mathcal A_1\to\cdots\to\mathcal A_L;D)$ for the scalar functions on $D$ given by
\begin{align*}
 \begin{aligned}
 \bm z^{(0)}&=\bm W^{(0)}\bm x+\bm b^{(0)},&& \bm x\in D,\\
 \bm z^{(j)}&=\sum_{i:\,\varrho_i\in\mathcal A_j}
 \bm W_i^{(j)}\varrho_i(\bm z^{(j-1)})+\bm b^{(j)},\qquad
 && 1\le j\le L,\\
 N(\bm x)&=\bm z^{(L)}.
 \end{aligned}\numberthis\label{eq:network}
\end{align*}
The activations act on each coordinate. A hidden unit applies a scalar activation function to a scalar preactivation. Each hidden width $m_0,\ldots,m_{L-1}$ is a positive integer, and the output is scalar. With $L=0$ the map is affine. We write $\varrho_i$ for a singleton layer set $\{\varrho_i\}$.
\end{definition}

\begin{definition}[Mixed networks]\label{def:mixed-networks}
We write $\fnn^\epsilon_{L,k}(D)$ when all hidden layers in \eqref{eq:network} use the same activation set, given by
\begin{align*}
 \mathcal A_j=
 \begin{cases}
 \{\varrho_1,\ldots,\varrho_k\},&\epsilon=+,\ k\ge1,\\
 \{\varrho_0,\ldots,\varrho_k\},&\epsilon=0,\ k\ge0
 \end{cases}
 ,\qquad 1\le j\le L.\numberthis\label{eq:mixed-activation-sets}
\end{align*}
\end{definition}

We call the networks in \eqref{eq:network} MLPs because each can be written as a standard multilayer perceptron of the same depth with one activation function per hidden layer.

\begin{lemma}[Single-activation form]\label{lem:single-activation-form}
The class in Definition~\ref{def:structured} is unchanged if every unit in layer $j$ uses the single activation $\sigma_j=\sum_{\varrho_r\in\mathcal A_j}\varrho_r$. The widths may change.
\end{lemma}
\begin{proof}
The proof generalizes the scaling argument in \cite[\S~2.3]{HuJinXu2026}. Let $\mathcal A_j=\{\varrho_{r_1},\ldots,\varrho_{r_s}\}$. For $q=0,\ldots,s-1$, positive homogeneity gives $\sigma_j(2^qt)=\sum_{p=1}^s(2^{r_p})^q\varrho_{r_p}(t)$, also when $r_p=0$. Since the numbers $2^{r_p}$ are distinct, Vandermonde inversion expresses each $\varrho_{r_p}(t)$ as a linear combination of the $s$ values $\sigma_j(2^qt)$, as in~\cite[Lemma~2]{deRugyAltherre2012}. A layer can compute these values in parallel by scaling the incoming weights and biases by $2^q$. These copies recover every term in \eqref{eq:network} at the same depth. Conversely, expanding $\sigma_j$ gives a mixed layer with the same outgoing weights for each activation.
\end{proof}

The same weights and biases define a network on either domain, so
\begin{align*}
 \fnn^\epsilon_{L,k}(\overline\Omega)
 =\fnn^\epsilon_{L,k}(\R^d)|_{\overline\Omega}.\numberthis\label{eq:restrictions}
\end{align*}
Moreover, for $0\le L\le M$ and $k\le a$, in the degree ranges of Definition~\ref{def:mixed-networks}, we have
\begin{align*}
 \begin{aligned}
 \fnn^\epsilon_{L,k}(D)&\subseteq\fnn^\epsilon_{M,a}(D),\quad
      &&a\ge1,\\
 \fnn^0_{L,0}(D)&\subseteq\fnn^0_{M,0}(D),\quad
      &&L\ge1.
 \end{aligned}\numberthis\label{eq:network-inclusions}
\end{align*}
For the first inclusion, enlarge the activation sets and use $t=\varrho_1(t)-\varrho_1(-t)$ to add hidden layers. For the second, use $\varrho_0(\varrho_0(t))=\varrho_0(t)$.

For $X\in\{\CPP,\PP\}$ and the activation sets of Definition~\ref{def:mixed-networks}, let $L_X^\epsilon(D;k)$ be the least depth at which every function in $X_k(D)$ has a representation. Each target may use its own widths and parameters. Thus
\begin{align*}
	L_X^\epsilon(D;k)=\inf\{L\in\Nzero:
	X_k(D)\subseteq\fnn^\epsilon_{L,k}(D)\},\qquad\inf\varnothing=\infty.\numberthis\label{eq:optimal-depth}
\end{align*}
By Lemma~\ref{lem:restriction} and \eqref{eq:restrictions}, any depth that suffices for $X_k(\R^d)$ also suffices for $X_k(D)$. Hence
\begin{align*}
 L_X^\epsilon(D;k)\le L_X^\epsilon(\R^d;k).\numberthis\label{eq:depth-restriction}
\end{align*}

\subsection{Polynomial evaluation}

\begin{lemma}[One-layer polynomial evaluation]\label{lem:polynomial-evaluation}
Let $m,k\ge1$ be integers. Then
\begin{align*}
 \P_k(\R^m)
 =\operatorname{span}\{\ell^k:\ell\in\P_1(\R^m)\}
 \subseteq\operatorname{span}\{\varrho_k\circ\ell:\ell\in\P_1(\R^m)\}.\numberthis\label{eq:polynomial-evaluation}
\end{align*}
\end{lemma}

\begin{proof}
The classical polarization identity \cite[Eq.~(22)]{MazurOrlicz1934} gives
\begin{align*}
 \prod_{i=1}^{s}c_i
 =\frac1{s!}\sum_{S\subseteq\{1,\ldots,s\}}(-1)^{s-|S|}
       \left(\sum_{i\in S}c_i\right)^s,\qquad s\ge1.\numberthis\label{eq:cpp-max-polarization}
\end{align*}
Apply it with $s=k$ to the coordinate factors of each monomial, padded with $1$'s. This gives the first identity in \eqref{eq:polynomial-evaluation}. The inclusion follows from
\begin{gather*}
 t^k=\varrho_k(t)+(-1)^k\varrho_k(-t)
 ,\qquad t\in\R.\numberthis\label{eq:signed-power-identity}
\end{gather*}
\end{proof}

\section{Optimal depth for CPP and PP targets}\label{sec:main-results}

\subsection{Depth classification}\label{sec:classification}

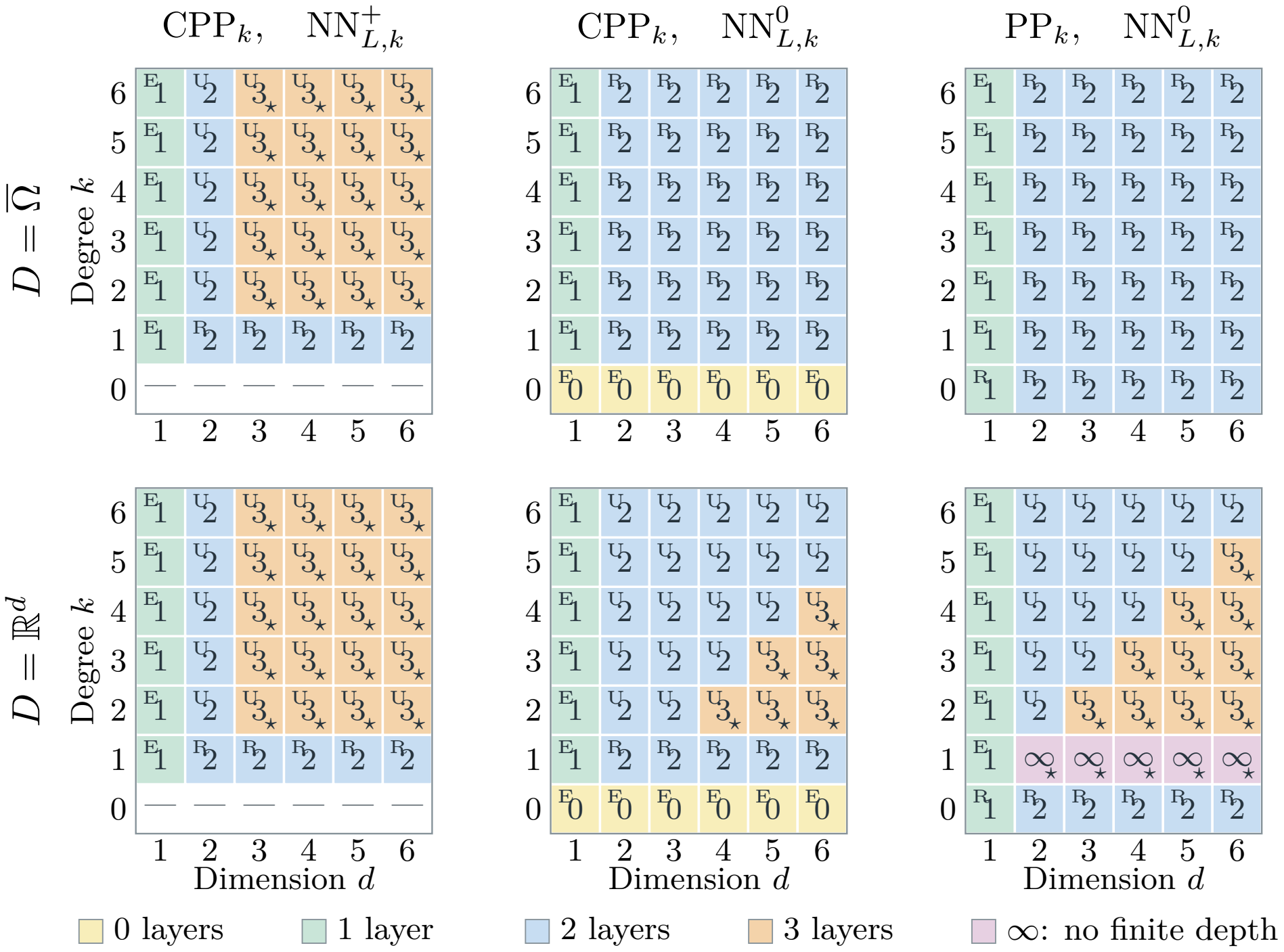
\begin{figure}[!ht]
\centering
\begingroup
\definecolor{depthOne}{HTML}{C9E5D8}
\definecolor{depthTwo}{HTML}{C7DDF2}
\definecolor{depthThree}{HTML}{F4D3AA}
\definecolor{depthInfinite}{HTML}{E7D0E2}
\definecolor{depthZero}{HTML}{F8EEBA}
\definecolor{depthInk}{HTML}{26333D}
\definecolor{depthRule}{HTML}{87939A}
\newcommand{\DepthMapPanel}[4]{%
  \begin{scope}[shift={(#1,#2)}]
    \foreach \dd in {1,...,6}{%
      \foreach \kk in {0,...,6}{%
        \def\depthSource{U}%
        \def\depthStar{0}%
        \ifcase#3\relax
        \or 
          \pgfmathtruncatemacro{\depthValue}{
            \dd==1 ? 1 : (\dd==2 || \kk==1 ? 2 : 3)}%
          \ifnum\dd>1\relax
            \ifnum\kk=1\relax\def\depthSource{R}\fi
            \ifnum\dd>2\relax
              \ifnum\kk>1\relax\def\depthStar{1}\fi
            \fi
          \fi
        \or 
          \pgfmathtruncatemacro{\depthValue}{\dd==1 ? 1 : 2}%
          \def\depthSource{R}%
        \or 
          \pgfmathtruncatemacro{\depthValue}{
            \dd==1 ? 1 : (\kk==1 || \kk>=\dd-1 ? 2 : 3)}%
          \ifnum\kk=1\relax\def\depthSource{R}\fi
          \ifnum\depthValue=3\relax\def\depthStar{1}\fi
        \or 
          \pgfmathtruncatemacro{\depthValue}{
            \dd==1 ? 1 : (\kk==1 ? 4 : (\kk>=\dd ? 2 : 3))}%
          \ifnum\depthValue=4\relax
            \def\depthSource{}\def\depthStar{1}%
          \fi
          \ifnum\depthValue=3\relax\def\depthStar{1}\fi
        \fi
        \ifnum\dd=1\relax\def\depthSource{E}\fi
        \ifnum\kk=0\relax
          \def\depthStar{0}%
          \ifnum#3=1\relax
            \def\depthValue{5}\def\depthSource{}%
          \else
            \ifnum#4=1\relax
              \def\depthValue{0}\def\depthSource{E}%
            \else
              \pgfmathtruncatemacro{\depthValue}{\dd==1 ? 1 : 2}%
              \def\depthSource{R}%
            \fi
          \fi
        \fi
        \ifcase\depthValue\relax\def\depthFill{depthZero}%
        \or\def\depthFill{depthOne}%
        \or\def\depthFill{depthTwo}%
        \or\def\depthFill{depthThree}%
        \or\def\depthFill{depthInfinite}%
        \or\def\depthFill{white}%
        \fi
        \path[fill=\depthFill,draw=white,line width=0.65pt]
          (\dd-1,\kk-1) rectangle (\dd,\kk);
        \node[text=depthInk,font=\fontsize{8.5}{8.5}\selectfont,
              inner sep=0pt] at (\dd-.5,\kk-.5)
          {\ifcase\depthValue\relax$0$\or$1$\or$2$\or$3$\or$\infty$\or
           \textemdash\fi};
        \node[text=depthInk,anchor=north west,
              font=\fontsize{5.2}{5.4}\selectfont,inner sep=0pt]
          at (\dd-.88,\kk-.10) {\depthSource};
        \ifnum\depthStar=1\relax
          \node[text=depthInk,anchor=south east,
                font=\fontsize{6.5}{6.5}\selectfont,inner sep=0pt]
            at (\dd-.10,\kk-.90) {$\star$};
        \fi
      }%
    }%
    \draw[depthRule,line width=.45pt] (0,-1) rectangle (6,6);
    \foreach \n in {1,...,6}{%
      \node[font=\footnotesize,inner sep=0pt]
        at (\n-.5,-1.34) {$\n$};
    }%
    \foreach \n in {0,...,6}{%
      \node[font=\footnotesize,inner sep=0pt]
        at (-.35,\n-.5) {$\n$};
    }%
    \ifdim#2pt=0pt\relax
      \node[font=\footnotesize,inner sep=0pt] at (3,-1.90)
        {Dimension $d$};
    \fi
    \ifdim#1pt=0pt\relax
      \node[font=\footnotesize,rotate=90,inner sep=0pt] at (-1.02,2.5)
        {Degree $k$};
    \fi
  \end{scope}%
}
\begin{tikzpicture}[x=.19in,y=.19in]
  \node[align=center,font=\small,inner sep=0pt]
    at (3,15.3) {$\CPP_k,\quad \fnn^+_{L,k}$};
  \node[align=center,font=\small,inner sep=0pt]
    at (11.4,15.3) {$\CPP_k,\quad \fnn^0_{L,k}$};
  \node[align=center,font=\small,inner sep=0pt]
    at (19.8,15.3) {$\PP_k,\quad \fnn^0_{L,k}$};
  \node[font=\normalsize,rotate=90,inner sep=0pt] at (-2.30,11.0)
    {$D=\overline\Omega$};
  \DepthMapPanel{0}{8.5}{1}{1}
  \DepthMapPanel{8.4}{8.5}{2}{1}
  \DepthMapPanel{16.8}{8.5}{2}{0}
  \node[font=\normalsize,rotate=90,inner sep=0pt] at (-2.30,2.5)
    {$D=\R^d$};
  \DepthMapPanel{0}{0}{1}{1}
  \DepthMapPanel{8.4}{0}{3}{1}
  \DepthMapPanel{16.8}{0}{4}{0}
  \foreach \xx/\col/\legendtext in
    {-1.15/depthZero/{0 layers},3.37/depthOne/{1 layer},
     7.89/depthTwo/{2 layers},12.41/depthThree/{3 layers},
     16.93/depthInfinite/{$\infty$: no finite depth}}{%
    \path[fill=\col,draw=depthRule,line width=.35pt]
      (\xx,-3.22) rectangle (\xx+.48,-2.74);
    \node[anchor=west,font=\footnotesize,inner sep=0pt]
      at (\xx+.69,-2.98) {\legendtext};
  }%
\end{tikzpicture}

\medskip
\begin{minipage}{.97\linewidth}
\footnotesize
The letters R, U, and E mark cited, newly proved, and elementary upper bounds, respectively. A star marks a lower bound proved here. A dash marks an activation set outside its stated degree range.
\end{minipage}
\endgroup
\caption{Optimal hidden-layer depths for $1\le d\le6$ and $0\le k\le6$, using ReLU powers through the target degree $k$, with $\relu^0$ as indicated.}
\label{fig:optimal-depth-map}
\end{figure}

\begin{theorem}[Optimal hidden depths]\label{thm:depth}
Let $D=\R^d$ or $\overline\Omega$.
\begin{enumerate}
\item For $d\ge2$ and $k\ge1$,
	\begin{align*}
		L_{\CPP}^{+}(D;k)&=\min\{d,k+1,3\},\numberthis\label{eq:depth-positive-cpp} \\
		L_{\CPP}^{0}(\overline\Omega;k)&=L_{\PP}^{0}(\overline\Omega;k)=2,\numberthis\label{eq:depth-bounded-step} \\
		L_{\CPP}^{0}(\R^d;k)&=
		\begin{cases}
			2,& k=1\ \text{or}\ k\ge d-1,\\
			3,& 2\le k<d-1,
		\end{cases} \numberthis\label{eq:depth-global-cpp-step} \\
		L_{\PP}^{0}(\R^d;k)&=
		\begin{cases}
			\infty,& k=1,\\
			2,& k\ge d,\\
			3,& 2\le k<d.
		\end{cases} \numberthis\label{eq:depth-global-pp-step}
	\end{align*}

\item For $d\ge1$ and $k=0$,
	\begin{align*}
		L_{\CPP}^{0}(D;0)=0,\qquad
		L_{\PP}^{0}(D;0)=\min\{d,2\}.\numberthis\label{eq:depth-zero}
\end{align*}

\item For $d=1$ and $k\ge1$,
	\begin{align*}
		L_{\CPP}^{+}(D;k)=L_{\CPP}^{0}(D;k)=L_{\PP}^{0}(D;k)=1.\numberthis\label{eq:depth-one-dimensional}
\end{align*}

\item For $d\ge1$ and $k\ge1$,
	\begin{align*}
		L_{\PP}^{+}(D;k)=\infty.\numberthis\label{eq:depth-positive-pp}
\end{align*}
\end{enumerate}
Figure~\ref{fig:optimal-depth-map} shows the cases for $d,k\le6$.
\end{theorem}

Sections~\ref{sec:proofs}--\ref{sec:step-thresholds} prove Theorem~\ref{thm:depth}. Section~\ref{sec:three-layer-constructions} gives the three-layer upper bounds, and Section~\ref{sec:common-cases} proves \eqref{eq:depth-zero}--\eqref{eq:depth-positive-pp}. For $L^+_{\CPP}$, Section~\ref{sec:two-layer-limitations} completes the proof of \eqref{eq:depth-positive-cpp} by determining when two hidden layers suffice. For $L^0_X$, Section~\ref{sec:bounded-step} proves \eqref{eq:depth-bounded-step} and treats the case $k=1$ on $\R^d$. For $k\ge2$, Section~\ref{sec:transverse-rank} proves the lower bounds in \eqref{eq:depth-global-cpp-step} and~\eqref{eq:depth-global-pp-step}, and Section~\ref{sec:global-step-constructions} gives the two-layer constructions.

\subsection{Higher powers and the role of \texorpdfstring{$\bm{\relu^0}$}{ReLU0}}

Since the polynomial pieces have degree at most $k$, it is natural to allow ReLU powers up to $k$, as in \eqref{eq:mixed-activation-sets}. But we can also let the highest power $a$ vary and ask for the least depth $L$ such that $X_k(D)\subseteq\fnn^\epsilon_{L,a}(D)$. In particular, can higher ReLU powers replace the third hidden layer?

The answer depends on whether the activation $\relu^0$ is available. With $\relu^0$, two hidden layers suffice to represent every function in $\PP_k(D)$ whenever $a\ge\max\{k,d\}$. Without $\relu^0$, if $d\ge3$ and $k\ge2$, no choice of $a\ge1$ allows two hidden layers to represent every function in $\CPP_k(D)$.

\begin{corollary}[The role of $\bm{\relu^0}$ at depth two]\label{cor:step-depth-separation}
Let $D=\R^d$ or $\overline\Omega$. With $\relu^0$, two hidden layers suffice for every $d\ge1$ and $k\ge0$ when powers through $\max\{k,d\}$ are available. In particular,
\begin{align*}
 \CPP_k(D)\subsetneq\PP_k(D)\subseteq\PP_{\max\{k,d\}}(D)
 \subseteq\fnn^0_{2,\max\{k,d\}}(D).\numberthis\label{eq:two-layers-larger-cap}
\end{align*}
For $d\ge3$ and $k\ge2$,
\begin{align*}
 \CPP_k(D)\not\subseteq\fnn^+_{2,a}(D)
 ,\qquad a\ge 1.\numberthis\label{eq:two-layers-positive-any-cap}
\end{align*}
\end{corollary}
\begin{proof}
Let $b=\max\{k,d\}$. Theorem~\ref{thm:depth} and \eqref{eq:network-inclusions} give $\PP_b(D)\subseteq\fnn^0_{2,b}(D)$. Since $k\le b$, this proves \eqref{eq:two-layers-larger-cap}. For \eqref{eq:two-layers-positive-any-cap}, take $F(u_1,u_2,t)=t\max\{0,u_1,u_2\}$ from \eqref{eq:positive-obstruction-target}. As in Corollary~\ref{cor:positive-two-global}, extend $F$ independently of the remaining coordinates when $d>3$, and translate it so that a short axis segment lies inside $D$ when $D$ is bounded. The resulting function belongs to $\CPP_2(D)\subseteq\CPP_k(D)$. For any $a\ge1$, the same corollary rules out a realization with two hidden layers and powers through $\max\{a,2\}$, and hence through $a$ by \eqref{eq:network-inclusions}.
\end{proof}

\section{Output spaces and width bounds for prescribed activations}
\label{sec:space-proofs}
Theorem~\ref{thm:depth} gives the least depth at which the network class contains the target space. The same network class can also contain functions outside every $\PP_m$. For instance, in $\R^2$ a network with two hidden layers realizes
\begin{align*}
 N(x,y)=\varrho_1(y-x^2)=\varrho_1(\varrho_1(y)-\varrho_1(-y)-\varrho_2(x)-\varrho_2(-x))\in \fnn^+_{2,2}(\R^2).\numberthis\label{eq:parabola}
\end{align*}
Its gradient jumps along the parabola $y=x^2$, which no finite union of lines can cover. Therefore, in this section we prescribe the activations in each layer to preserve polyhedral partitions. For each such architecture, we identify the output space and determine the least depth at which it stabilizes. The depth classifications in the next two subsections assume $d\ge2$ and $k\ge1$.

\subsection{The degree-one case}
For $k=1$, $\fnn^+_{L,1}$ uses ReLU throughout. Brunck et al.~\cite[Theorem~1]{BrunckEtAl2026} proved that, in every dimension,
\begin{align*}
 \CPP_1(\R^d)\subseteq\fnn^+_{2,1}(\R^d).\numberthis\label{eq:cpwl-upper}
\end{align*}
To describe the outputs of $\fnn^0_{L,1}$ on $\R^d$, define
\begin{align*}
 \mathcal S_d
 :=\CPP_1(\R^d)+\bigl\{b\in\PP_1(\R^d):\sup_{\bm x\in\R^d}|b(\bm x)|<\infty\bigr\}.
 \numberthis\label{eq:stable-affine-space}
\end{align*}

\begin{theorem}[Stabilization at depth two]\label{thm:exact-classes}
Let $d\ge2$ and let $D=\R^d$ or $\overline\Omega$. For every $L\ge2$,
\begin{align*}
 \CPP_1(D)
   &=\fnn^+_{L,1}(D)=\mathrm{MLP}(\varrho_1\to\varrho_1;D),
     \numberthis\label{eq:affine-cpp-depth}\\
 \PP_1(\overline\Omega)
   &=\fnn^0_{L,1}(\overline\Omega)
     =\mathrm{MLP}(\{\varrho_0,\varrho_1\}\to\varrho_1;\overline\Omega),
     \numberthis\label{eq:affine-pp-bounded-depth}\\
 \PP_1(\R^d)\supsetneq\mathcal S_d
   &=\fnn^0_{L,1}(\R^d)
     =\mathrm{MLP}(\{\varrho_0,\varrho_1\}\to\varrho_1;\R^d).
     \numberthis\label{eq:affine-pp-global-depth}
\end{align*}
Each space stabilizes at depth two, as shown in Figure~\ref{fig:affine-depth}. In \eqref{eq:affine-pp-bounded-depth} and \eqref{eq:affine-pp-global-depth}, all $\relu^0$ units may be confined to the first layer.
\end{theorem}
\begin{proof}
Equation~\eqref{eq:cpwl-upper}, Lemma~\ref{lem:restriction}, and the nesting in \eqref{eq:network-inclusions} give \eqref{eq:affine-cpp-depth}, since every ReLU network is continuous piecewise affine. For \eqref{eq:affine-pp-bounded-depth}, Proposition~\ref{prop:bounded-step-upper} gives the two-layer representation, and every $\relu^0$/ReLU network is piecewise affine. Proposition~\ref{prop:step-infinite} identifies the full-space outputs in \eqref{eq:affine-pp-global-depth}, and Corollary~\ref{cor:step-relu-increment} proves the strict inclusion. On either domain, Proposition~\ref{prop:one-lower} gives a $\CPP_1$ target that requires two layers even with $\relu^0$. This proves minimality in all three cases.
\end{proof}

\definecolor{spaceOne}{HTML}{C9E5D8}
\definecolor{spaceTwo}{HTML}{C7DDF2}
\definecolor{spaceThree}{HTML}{F4D3AA}
\definecolor{spaceAmbient}{HTML}{F4F2EF}
\definecolor{spaceRule}{HTML}{57636A}
\tikzset{depth spaces/.style={x=1cm,y=1cm,font=\small,
region/.style={draw=spaceRule,rounded corners=5pt,line width=.55pt}, heading/.style={font=\small\bfseries},depth/.style={font=\small}}}

\begin{figure}[!htb]
\centering
\begin{tikzpicture}[depth spaces]
  \begin{scope}
    \node[heading] at (0,2.99) {ReLU};
    \node at (0,2.62) {$D=\R^d$ or $\overline\Omega$};
    \draw[region,fill=spaceTwo] (-2.43,0) rectangle (2.43,2.30);
    \node at (0,1.92) {$\CPP_1(D),\quad L\ge2$};
    \draw[region,fill=spaceOne] (-1.25,.35) rectangle (1.25,.87);
    \node[depth] at (0,.61) {$L=1$};
  \end{scope}
  \begin{scope}[xshift=5.22cm]
    \node[heading] at (0,2.99) {$\bm{\relu^0}$ and ReLU};
    \node at (0,2.62) {$D=\overline\Omega$};
    \draw[region,fill=spaceTwo] (-2.43,0) rectangle (2.43,2.30);
    \node at (0,1.92) {$\PP_1(\overline\Omega),\quad L\ge2$};
    \draw[region,fill=spaceOne] (-1.25,.35) rectangle (1.25,.87);
    \node[depth] at (0,.61) {$L=1$};
  \end{scope}
  \begin{scope}[xshift=10.44cm]
    \node[heading] at (0,2.99) {$\bm{\relu^0}$ and ReLU};
    \node at (0,2.62) {$D=\R^d$};
    \draw[region,fill=spaceAmbient] (-2.43,0) rectangle (2.43,2.30);
    \node at (-1.26,1.99) {$\PP_1(\R^d)$};
    \fill (0,1.99) circle (1.35pt);
    \node[anchor=west,inner xsep=3pt] at (0,1.99) {$x_1\varrho_0(x_2)$};
    \draw[region,fill=spaceTwo] (-2.07,.13) rectangle (2.07,1.67);
    \node at (0,1.37) {$\mathcal S_d,\quad L\ge2$};
    \draw[region,fill=spaceOne] (-1.25,.35) rectangle (1.25,.87);
    \node[depth] at (0,.61) {$L=1$};
  \end{scope}
\end{tikzpicture}
\caption{Network spaces $\fnn^\epsilon_{L,1}(D)$ by depth $L$ for $d\ge2$ (Theorem~\ref{thm:exact-classes}).}
\label{fig:affine-depth}
\end{figure}
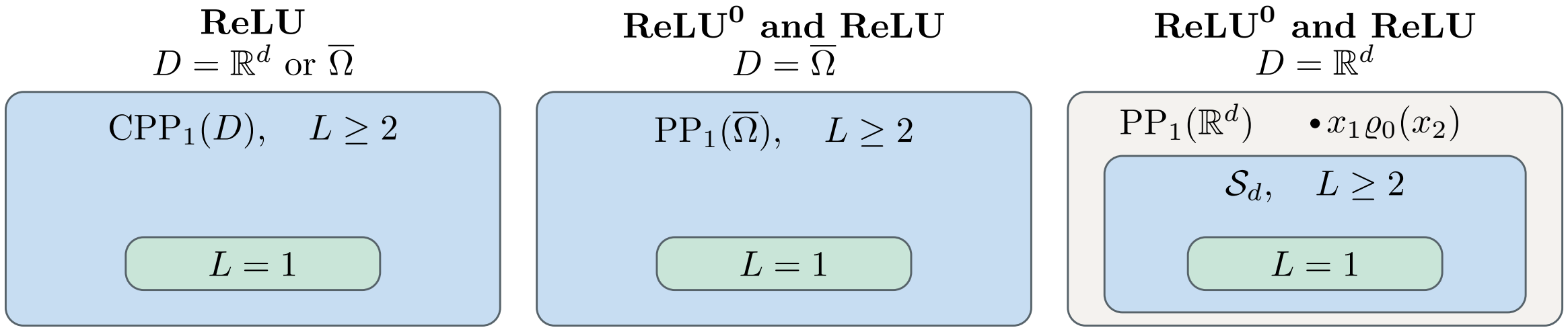

\subsection{Higher degrees with a fixed final power}
For $k\ge2$, we use ReLU and optional $\relu^0$ in the earlier layers to retain piecewise affine inputs to the final power $\varrho_k$. Set $\mathcal A_+=\{\varrho_1\}$ and $\mathcal A_0=\{\varrho_0,\varrho_1\}$. For $L\ge1$ and $\epsilon\in\{+,0\}$, write
\begin{align*}
 \mathcal M^\epsilon_{L,k}(D)
 :=\mathrm{MLP}\bigl(\underbrace{\mathcal A_\epsilon\to\cdots\to\mathcal A_\epsilon}_{L-1\text{ layers}}
              \to\varrho_k;D\bigr).
 \numberthis\label{eq:fixed-final-class}
\end{align*}
Each such network induces a polyhedral partition of $D$. Hence
\begin{align*}
	\mathcal M^+_{L,k}(D)\subseteq\CPP_k(D), \qquad \mathcal M^0_{L,k}(D)\subseteq\PP_k(D).\numberthis\label{eq:fixed-final-inclusions}
\end{align*}
For the full-space case, set
\begin{gather*}
 \mathcal S_{d,k}
 :=\CPP_k(\R^d)+\left\{r\in\PP_k(\R^d):
       \sup_{\bm x\in\R^d}\frac{|r(\bm x)|}{(1+\|\bm x\|_\infty)^{k-1}}<\infty\right\}
 ,\qquad k\ge1.\numberthis\label{eq:stable-higher-degree-space}
\end{gather*}
At $k=1$ this gives $\mathcal S_{d,1}=\mathcal S_d$ from \eqref{eq:stable-affine-space}. For $d,k\ge2$, Lemma~\ref{lem:fixed-final-span} gives the equivalent description $\mathcal S_{d,k}=\operatorname{span}\{\varrho_k\circ z:z\in\mathcal S_d\}$.

For $L\ge3$, Theorem~\ref{thm:exact-classes} allows us to replace the first $L-1$ layers in \eqref{eq:fixed-final-class} by the two-layer architecture $\mathcal A_\epsilon\to\varrho_1$. We now characterize the resulting network spaces.

\Needspace{4\baselineskip}
\begin{theorem}[Depth with a fixed final power]\label{thm:fixed-final-depth}\label{cor:fixed-final-depth}
Let $d\ge2$ and let $D=\R^d$ or $\overline\Omega$. Then for $k\ge2$,
\begin{align*}
 \CPP_k(D)
  &=\mathcal M^+_{L,k}(D)=\mathrm{MLP}(\varrho_1\to\varrho_1\to\varrho_k;D),
    &&L\ge3, \numberthis\label{eq:fixed-final-cpp}\\
 \PP_k(\overline\Omega)
  &=\mathcal M^0_{L,k}(\overline\Omega)=\mathrm{MLP}(\{\varrho_0,\varrho_1\}\to\varrho_k;\overline\Omega),
    &&L\ge2, \numberthis\label{eq:fixed-final-bounded}\\
 \PP_k(\R^d)\supsetneq\mathcal S_{d,k}
  &=\mathcal M^0_{L,k}(\R^d)
    =\mathrm{MLP}(\{\varrho_0,\varrho_1\}\to\varrho_1\to\varrho_k;\R^d),
    &&L\ge3. \numberthis\label{eq:fixed-final-global}
\end{align*}
The least stabilization depths are three in \eqref{eq:fixed-final-cpp} and two in \eqref{eq:fixed-final-bounded}. In \eqref{eq:fixed-final-global} this depth is two for $d=2$ and three for $d\ge3$ (Figure~\ref{fig:fixed-final-depth}).
\end{theorem}
The proof is given in Appendix~\ref{app:output-stabilization}.

\begin{figure}[!htb]
\centering
\begingroup
\begin{tikzpicture}[depth spaces]
  \begin{scope}
    \node[heading] at (0,2.99) {ReLU};
    \node at (0,2.62) {$D=\R^d$ or $\overline\Omega$};
    \draw[region,fill=spaceThree] (-2.43,0) rectangle (2.43,2.30);
    \node at (0,1.92) {$\CPP_k(D),\quad L\ge3$};
    \draw[region,fill=spaceTwo] (-1.88,.18) rectangle (1.88,1.54);
    \node[depth] at (0,1.20) {$L=2$};
    \draw[region,fill=spaceOne] (-1.25,.35) rectangle (1.25,.87);
    \node[depth] at (0,.61) {$L=1$};
  \end{scope}
  \begin{scope}[xshift=5.22cm]
    \node[heading] at (0,2.99) {$\bm{\relu^0}$ and ReLU};
    \node at (0,2.62) {$D=\overline\Omega$};
    \draw[region,fill=spaceTwo] (-2.43,0) rectangle (2.43,2.30);
    \node at (0,1.92) {$\PP_k(\overline\Omega),\quad L\ge2$};
    \draw[region,fill=spaceOne] (-1.25,.35) rectangle (1.25,.87);
    \node[depth] at (0,.61) {$L=1$};
  \end{scope}
  \begin{scope}[xshift=10.44cm]
    \node[heading] at (0,2.99) {$\bm{\relu^0}$ and ReLU};
    \node at (0,2.62) {$D=\R^d$};
    \draw[region,fill=spaceAmbient] (-2.43,0) rectangle (2.43,2.30);
    \node at (-1.26,1.99) {$\PP_k(\R^d)$};
    \fill (0,1.99) circle (1.35pt);
    \node[anchor=west,inner xsep=3pt] at (0,1.99) {$x_1^k\varrho_0(x_2)$};
    \draw[region,fill=spaceThree] (-2.07,.13) rectangle (2.07,1.67);
    \node[depth] at (0,1.40) {$\mathcal S_{d,k}$,\quad $L\ge3$};
    \draw[region,fill=spaceTwo] (-1.68,.26) rectangle (1.68,1.15);
    \node[depth] at (0,.93) {$L=2$};
    \draw[region,fill=spaceOne] (-1.22,.38) rectangle (1.22,.71);
    \node[depth] at (0,.545) {$L=1$};
  \end{scope}
\end{tikzpicture}
\endgroup
\caption{Network spaces $\mathcal M^\epsilon_{L,k}(D)$ by depth $L$ for $d\ge3$ and $k\ge2$ (Theorem~\ref{thm:fixed-final-depth}).}
\label{fig:fixed-final-depth}
\end{figure}
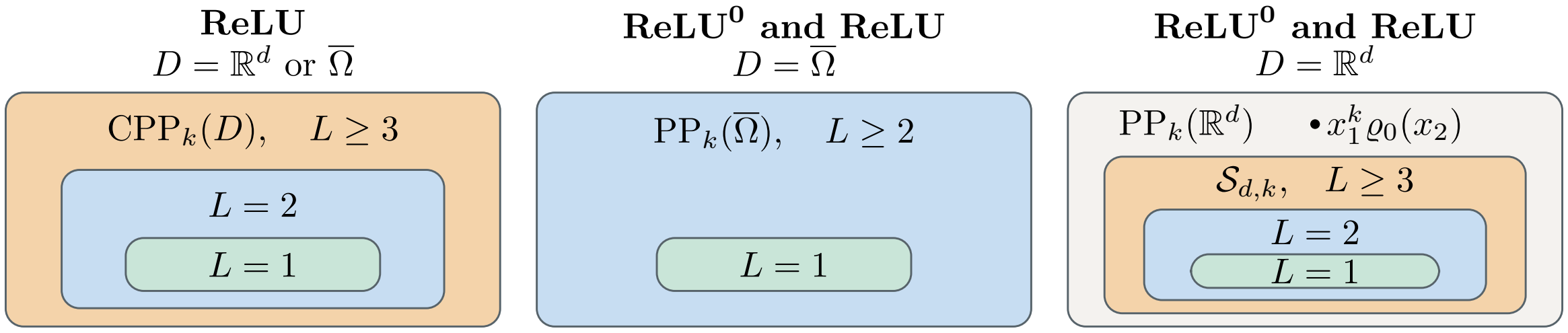

\begin{remark}[Two layers in the plane]
When $d=2$, allowing all positive powers through $k$ in the second layer gives $\mathrm{MLP}(\varrho_1\to\{\varrho_1,\ldots,\varrho_k\};D)=\CPP_k(D)$ by Proposition~\ref{prop:cpp-plane} and Lemma~\ref{lem:restriction}.
\end{remark}

For $d\ge2$, \eqref{eq:affine-pp-global-depth} and \eqref{eq:fixed-final-global} show that, with final power $\varrho_k$, the output space remains a proper subspace of $\PP_k(\R^d)$ at every depth. But if we allow the power in the last layer to increase with the dimension, then two hidden layers suffice to represent every function in $\PP_k(\R^d)$ for all $d,k\ge1$.

\begin{proposition}[Two-layer PP representation with higher final power]\label{prop:pp-higher-final-power}
For $d,k\ge1$,
\begin{align*}
 \PP_k(\R^d)\subseteq
 \mathrm{MLP}(\{\varrho_0,\varrho_1\}\to\varrho_{k+d-1};\R^d).
 \numberthis\label{eq:pp-higher-final-power}
\end{align*}
\end{proposition}
The proof is given in Appendix~\ref{app:higher-final-power}.

\subsection{Width bounds on a prescribed simplicial mesh}\label{sec:mesh-widths}
The identities \eqref{eq:fixed-final-cpp} and \eqref{eq:fixed-final-bounded} characterize the output spaces at fixed depth. They leave open how wide the hidden layers must be to represent a given continuous or discontinuous piecewise polynomial. In particular, once a mesh and a polynomial degree are fixed, what widths suffice to represent every finite element function in the corresponding space?

For the width bounds, let $d,k\ge1$ and use \eqref{eq:fixed-final-class} also at $k=1$. Let $\Omega$ be a bounded convex polyhedral domain and $\mathcal T$ a conforming mesh of $\overline\Omega$ into closed $d$-simplices. For a polyhedral mesh on a general bounded polyhedral domain, one can triangulate an enclosing box so that the induced triangulation refines the original mesh. Extending the finite element data to the box as in the proof of Lemma~\ref{lem:restriction} and restricting the resulting network gives width bounds in terms of the enlarged mesh.

For the two-layer architecture in \eqref{eq:fixed-final-bounded}, Hu, Jin, and Xu~\cite[Theorem~8 and Corollary~14]{HuJinXu2026} give explicit width bounds for both discontinuous and continuous finite element functions. Let $\mathcal P$ consist of the relative interiors of the mesh faces of all dimensions. Define the pointwise spaces
\begin{align*}
 \begin{aligned}
 V_k^{\mathrm{DG}}(\mathcal T)
 &=\{v:\overline\Omega\to\R:\ v|_Q\in\P_k(\R^d)|_Q,\ \forall Q\in\mathcal P\}
   \subseteq\PP_k(\overline\Omega),\\
 V_k(\mathcal T)&=V_k^{\mathrm{DG}}(\mathcal T)\cap C(\overline\Omega)
   \subseteq\CPP_k(\overline\Omega).
 \end{aligned}\numberthis\label{eq:mesh-fe-spaces}
\end{align*}
Let $N_j$ be the number of $j$-dimensional mesh faces, so that $N_d$ is the number of elements. Let $H_{\mathcal T}$ count the distinct hyperplanes supporting mesh facets. With $M=\dim\P_k(\R^d)=\binom{d+k}{d}$, their two-channel networks in $\mathcal M^0_{2,k}(\overline\Omega)$ can represent every function in the spaces defined by \eqref{eq:mesh-fe-spaces} pointwise with the respective widths
\begin{align*}
 (m_0,m_1)=
 \begin{cases}
  \bigl(2H_{\mathcal T},\,M\sum_{j=0}^d N_j\bigr), & \text{for }V_k^{\mathrm{DG}}(\mathcal T),\\
  (2H_{\mathcal T},\,MN_d), & \text{for }V_k(\mathcal T).
 \end{cases}
 \numberthis\label{eq:mesh-threshold-widths}
\end{align*}
Here $m_0=2H_{\mathcal T}$ counts shared affine preactivations in \eqref{eq:network}. Applying both $\varrho_0$ and $\varrho_1$ to each gives $4H_{\mathcal T}$ scalar first-layer units~\cite[\S~2.3]{HuJinXu2026}. Convexity ensures the star condition for the continuous construction.

Their count of stored entries gives $O_{d,k}(N_d)$ nonzero parameters for the general construction~\cite[Corollary~15]{HuJinXu2026}. The same bound holds for the continuous construction, since each second-layer unit uses only the barycentric coordinates of a single simplex~\cite[(4.4)]{HuJinXu2026}. Let $\Delta$ be the maximum number of elements incident to a vertex. Since $N_d\le\dim V_k^{\mathrm{DG}}(\mathcal T)$ and $(d+1)N_d\le\Delta N_0\le\Delta\dim V_k(\mathcal T)$, the respective bounds are $O_{d,k}(\dim V_k^{\mathrm{DG}}(\mathcal T))$ and $O_{d,k,\Delta}(\dim V_k(\mathcal T))$.

We now consider the continuous Lagrange space $V_k(\mathcal T)$ with the three-layer architecture $\varrho_1\to\varrho_1\to\varrho_k$. Let $\mathcal V$ be the mesh vertex set and $t_v$ the number of elements containing $v$, so that $\Delta=\max_{v\in\mathcal V}t_v$. Let $N_{d-1}^{\mathrm{int}}$ count the interior mesh facets. Let $b_m$ denote the second-layer width in Zimmermann's construction for the maximum of $m$ inputs~\cite[Theorem~2 and the subsequent remark]{Zimmermann2026}. Then $b_1=b_2=2$ and
\begin{align*}
 b_m= 3^{m-2}\sum_{i=2}^{m-1}\binom{m}{i}\frac{i!}{2}(m-i)i^{m-i-1}-m(m-1)+2, \qquad m\ge3.
 \numberthis\label{eq:mesh-max-width}
\end{align*}
With the convention $\binom{p}{m}=0$ for $m>p$, write $B_d(p)=\sum_{m=1}^{d+1}b_m\binom{p}{m}$ with $p\in\Nzero$.
\begin{proposition}[Widths for continuous finite element functions]\label{prop:mesh-widths}
For $d,k\ge1$, the following inclusion holds pointwise on $\overline\Omega$.
\begin{align*}
 V_k(\mathcal T)\subseteq\mathcal M^+_{3,k}(\overline\Omega)
 =\mathrm{MLP}(\varrho_1\to\varrho_1\to\varrho_k;\overline\Omega).
 \numberthis\label{eq:mesh-cpp-representation}
\end{align*}
The first two hidden layers can be fixed by $\mathcal T$ and the third by $\mathcal T$ and $k$. Only the output layer depends on the target function. The three hidden layers use at most $m_0$, $m_1$, and $m_2$ units, where
\begin{align*}
 (m_0,m_1,m_2)=\left(
 H_{\mathcal T}+\sum_{v\in\mathcal V}\binom{t_v}{2}-dN_{d-1}^{\mathrm{int}},\ \ 
 \sum_{v\in\mathcal V}B_d(t_v+1),\ \ 
 \dim V_k(\mathcal T)\right).
 \numberthis\label{eq:mesh-width-local}
\end{align*}
These bounds satisfy
\begin{align*}
 m_0&\le H_{\mathcal T}+\tfrac12(d+1)(\Delta-1)N_d-dN_{d-1}^{\mathrm{int}}=O_{d,\Delta}(N_d),
     \numberthis\label{eq:mesh-width-incidence}\\
 m_1&\le \frac{d+1}{\Delta}B_d(\Delta+1)\,N_d
       \le (d+1)(6\Delta)^d N_d=O_{d,\Delta}(N_d),
     \numberthis\label{eq:mesh-width-incidence-second}\\
 m_2&\le MN_d=O_{d,k}(N_d).
     \numberthis\label{eq:mesh-width-local-third}
\end{align*}
Let $P(N)$ denote the number of nonzero weights and biases in the resulting network $N$. Then
\begin{align*}
 P(N)=O_{d,\Delta}\bigl(\dim V_k(\mathcal T)\bigr)=O_{d,k,\Delta}(N_d).
 \numberthis\label{eq:mesh-parameter-complexity}
\end{align*}
\end{proposition}
The proof is given in Appendix~\ref{app:mesh-width-proof}.

\section{Three-layer constructions and elementary depth bounds}\label{sec:proofs}
For $d\ge1$, three hidden layers with positive ReLU powers through $k$ suffice to represent every function in $\CPP_k(\R^d)$ when $k\ge1$. With $\relu^0$ also available, three hidden layers suffice for $\PP_k(\R^d)$ when $k\ge2$. These bounds follow from the cell-indicator representation of $\PP_k(\R^d)$ in \eqref{eq:pp-cell-decomposition} and the following representation of $\CPP_k(\R^d)$ by powers of affine maxima, proved in Appendix~\ref{app:affine-max-decomposition}.

\begin{theorem}[Affine max-power representation]\label{lem:cpp-affine-max}
Let $d\ge1$ and $k\ge1$. Then
\begin{align*}
 \CPP_k(\R^d)
 =\operatorname{span}\!
 \left\{\bigl(\max\{0,\ell_1,\ldots,\ell_N\}\bigr)^r
 \;\middle|\;
 \begin{array}{l}
 r\in\{1,\ldots,k\},\quad N\in\{1,\ldots,d\},\\
 \ell_1,\ldots,\ell_N\in\P_1(\R^d)
 \end{array}\right\}.\numberthis\label{eq:cpp-affine-max}
\end{align*}
\end{theorem}

\subsection{Three-layer constructions}\label{sec:three-layer-constructions}

\begin{proposition}[Three hidden layers for CPP functions]\label{prop:cpp-three}
Let $d\ge1$ and $k\ge1$. Then
\begin{align*}
 \CPP_k(\R^d)\subseteq\fnn^+_{3,k}(\R^d).\numberthis\label{eq:cpp-three-upper}
\end{align*}
More precisely,
\begin{align*}
 \CPP_k(\R^d)\subseteq
 \mathrm{MLP}(\varrho_1\to\varrho_1\to\varrho_k;\R^d).\numberthis\label{eq:cpp-three-mlp}
\end{align*}
\end{proposition}
\begin{proof}
By Theorem~\ref{lem:cpp-affine-max}, it suffices to represent each power $h^r$, where $h=\max\{0,\ell_1,\ldots,\ell_N\}$, $1\le N\le d$, and $1\le r\le k$. Since $h\in\CPP_1(\R^d)$, the first two layers represent it by \eqref{eq:cpwl-upper}. For $1\le r\le k$, Lemma~\ref{lem:polynomial-evaluation} gives coefficients such that $t^r=\sum_{j=1}^{J}c_j\varrho_k(a_jt+b_j)$. Substituting $t=h$ realizes $h^r$ in the architecture of \eqref{eq:cpp-three-mlp}.
\end{proof}

\begin{proposition}[Three hidden layers for PP functions with $\bm{\relu^0}$]\label{prop:pp-three}
Let $d\ge1$ and $k\ge2$. Then
\begin{align*}
 \PP_k(\R^d)\subseteq\fnn^0_{3,k}(\R^d).\numberthis\label{eq:pp-three-upper}
\end{align*}
More precisely,
\begin{align*}
 \PP_k(\R^d)\subseteq
 \mathrm{MLP}(\{\varrho_0,\varrho_k\}
 \to\{\varrho_0,\varrho_1\}\to\varrho_2;\R^d).\numberthis\label{eq:pp-three-mlp}
\end{align*}
\end{proposition}
\begin{proof}
By \eqref{eq:pp-cell-decomposition}, it suffices to realize $p\mathbf1_Q$ for $p\in\P_k(\R^d)$ and a cell $Q$. Since $Q=\relint\overline Q$, two hidden layers of $\relu^0$ realize $\mathbf1_Q$ by \cite[Lemma~3]{KhalifeChengBasu2024}. In parallel, Lemma~\ref{lem:polynomial-evaluation} represents $p$ as a linear combination of first-layer $\varrho_k$ units, and the second layer transmits it by $p=\varrho_1(p)-\varrho_1(-p)$. The last hidden layer uses $\varrho_2$ to multiply $p$ and $\mathbf1_Q$ by the difference-of-squares identity \cite[Property~4.1]{HeXu2024},
\begin{align*}
 p\mathbf1_Q=\tfrac14\bigl[
   \varrho_2(p+\mathbf1_Q)+\varrho_2(-p-\mathbf1_Q)
   -\varrho_2(p-\mathbf1_Q)-\varrho_2(-p+\mathbf1_Q)\bigr].\numberthis\label{eq:cell-difference-of-squares}
\end{align*}
This realizes $p\mathbf1_Q$ in the architecture of \eqref{eq:pp-three-mlp}.
\end{proof}

\subsection{Elementary cases}\label{sec:common-cases}

\begin{proposition}[Zero and one hidden layer]\label{prop:one-lower}
Let $d\ge1$, $k\ge0$, $D=\R^d$ or $\overline\Omega$, $X\in\{\CPP,\PP\}$, and $\epsilon\in\{+,0\}$. Assume $k\ge1$ when $\epsilon=+$. Then
\begin{align*}
 L_{\CPP}^0(D;0)=0,\qquad
 L_X^\epsilon(D;k)\ge\min\{d,2\}
 \quad\bigl((X,k)\ne(\CPP,0)\bigr).\numberthis\label{eq:elementary-depth-lower}
\end{align*}
\end{proposition}
\begin{proof}
Since $D$ is connected, every function in $\CPP_0(D)$ is constant. Hence $L_{\CPP}^0(D;0)=0$. For $(X,k)\ne(\CPP,0)$, the space $X_k(D)$ contains a nonaffine function, so $L_X^\epsilon(D;k)\ge1$.

For $d\ge2$, after translating an interior point of $D$ to the origin, it suffices to consider targets depending only on $x_1,x_2$ and restrict the network to the $(x_1,x_2)$-plane. For any hyperplane $H$, every $f\in\fnn^\epsilon_{1,k}(D)$ is either differentiable at almost every point of $H\cap\operatorname{int}D$ or nondifferentiable at almost every such point, with respect to surface measure on $H$. Indeed, away from the other switching hyperplanes, $f$ is locally a polynomial plus the same univariate function of the signed distance to $H$. Now take
\begin{gather*}
f(x_1,x_2)=
\begin{cases}
	\mathbf{1}_{\{x_1>0,\,x_2>0\}}, & k=0,\\
	\max\{0,\min\{x_1,x_2\}\}, & k\ge1.
\end{cases}\numberthis\label{eq:one-layer-obstruction}
\end{gather*}
On the line $x_1=0$ near the origin, $f$ is nondifferentiable when $x_2>0$ and differentiable when $x_2<0$. Both segments have positive length, contradicting the alternative property.
\end{proof}

\paragraph{Proof of \eqref{eq:depth-zero}.}\label{sec:degree-zero}
Proposition~\ref{prop:one-lower} gives the lower bounds. On $\R^d$, Khalife, Cheng, and Basu~\cite[Theorem~1]{KhalifeChengBasu2024} show that one hidden layer of $\relu^0$ suffices for $d=1$ and two suffice for $d\ge2$. Restriction to $\overline\Omega$ gives the same upper bounds by \eqref{eq:depth-restriction}.

\paragraph{Proof of \eqref{eq:depth-one-dimensional}.}\label{sec:one-d}
Combine Proposition~\ref{prop:one-lower} and the following upper bound.
\begin{proposition}[One hidden layer in one dimension]\label{prop:basic-upper}
For $d=1$ and $k\ge1$,
\begin{align*}
 L_{\CPP}^\epsilon(D;k)\le1\quad(\epsilon\in\{+,0\}),\qquad
 L_{\PP}^0(D;k)\le1.\numberthis\label{eq:one-dimensional-upper}
\end{align*}
\end{proposition}
\begin{proof}
By \eqref{eq:depth-restriction}, it suffices to work on $\R$. Let $f\in\PP_k(\R)$ have breakpoints $t_1<\cdots<t_n$ and polynomial pieces $p_0,\ldots,p_n\in\P_k(\R)$ on the successive open intervals. For $1\le j\le n$, write $p_j(x)-p_{j-1}(x)=\sum_{r=0}^k a_{jr}(x-t_j)^r$ and set $b_j=f(t_j)-p_{j-1}(t_j)$. Adding the successive polynomial differences and correcting the value at each breakpoint gives
\begin{align*}
 f(x)=p_0(x)+\sum_{j=1}^n\left(
    \sum_{r=0}^k a_{jr}\varrho_r(x-t_j)
    +b_j\mathbf1_{\{t_j\}}(x)\right),\quad x\in\R.\numberthis\label{eq:one-dimensional-expansion}
\end{align*}
If $f\in\CPP_k(\R)$, then $a_{j0}=b_j=0$ for every $j$, so only positive powers are needed. In the general case, the point indicator is $\mathbf1_{\{t_j\}}(x)=1-\varrho_0(x-t_j)-\varrho_0(t_j-x)$. Lemma~\ref{lem:polynomial-evaluation} represents $p_0$ in the same hidden layer, which proves both upper bounds.
\end{proof}

\paragraph{Proof of \eqref{eq:depth-positive-pp}.}\label{sec:positive-pp}
For $k\ge1$, all networks in $\fnn^+_{L,k}(D)$ are continuous, but there are discontinuous functions in $\PP_k(D)$.

\section{Optimal depth for CPP targets with positive powers}
\label{sec:two-layer-limitations}

For $d\ge2$ and $k\ge1$, Propositions~\ref{prop:one-lower} and~\ref{prop:cpp-three} and the restriction bound \eqref{eq:depth-restriction} give $2\le L_{\CPP}^{+}(D;k)\le3$ on both $\R^d$ and $\overline\Omega$. We prove \eqref{eq:depth-positive-cpp} by showing that two hidden layers suffice exactly when $k=1$ or $d=2$.

\subsection{Two-layer cases}
\label{sec:two-layer-cases}
When $k=1$, \eqref{eq:cpwl-upper} gives a ReLU representation with two hidden layers in every dimension $d\ge2$. For $d=2$, the proposition below shows two layers also suffice for every degree $k\ge1$.

\begin{proposition}[Two hidden layers in the plane]\label{prop:cpp-plane}
Let $k\ge1$. Then
	\begin{align*}
	\CPP_k(\R^2)\subseteq\fnn^+_{2,k}(\R^2).\numberthis\label{eq:cpp-plane-upper}
\end{align*}
More precisely,
	\begin{align*}
	\CPP_k(\R^2)\subseteq
	\mathrm{MLP}(\varrho_1\to\{\varrho_1,\ldots,\varrho_k\};\R^2).\numberthis\label{eq:cpp-plane-mlp}
\end{align*}
\end{proposition}
\begin{proof}
By Theorem~\ref{lem:cpp-affine-max}, it suffices to represent the powers $\max\{0,a,b\}^r$ for affine $a,b$ and $1\le r\le k$. Each power is represented by
	\begin{align*}
		\max\{0,a,b\}^r=\varrho_r\bigl(b+\varrho_1(a-b)\bigr)=\varrho_r\bigl(\varrho_1(b)-\varrho_1(-b)+\varrho_1(a-b)\bigr).\numberthis\label{eq:planar-max-power}
\end{align*}
\end{proof}

By \eqref{eq:depth-restriction}, both upper bounds also hold on $\overline\Omega$. Together with Proposition~\ref{prop:one-lower}, they give $L_{\CPP}^{+}(D;k)=2$ for $d\ge2$ whenever $k=1$ or $d=2$.

\subsection{Necessity of a third hidden layer}

It remains to rule out two hidden layers for $d\ge3$ and $k\ge2$. The smallest case, $(d,k)=(3,2)$, provides a single example for the entire range. We take the generator from \eqref{eq:cpp-affine-max} given by
\begin{align*}
	G(x_0,x_1,x_2)=\max\{0,x_0,x_1,x_2\}^2.\numberthis\label{eq:quadratic-max-target}
\end{align*}
Along the positive diagonal, all three coordinates attain the maximum. To study the behavior of $G$ around this diagonal, write $x_0=t$, $x_1=t+u_1$, $x_2=t+u_2$ and let $q(u_1,u_2)=\max\{0,u_1,u_2\}$. In these coordinates the diagonal is the $t$-axis, and for $t>0$ we have
\begin{align*}
	G(t,t+u_1,t+u_2)
	=\bigl(t+q(u_1,u_2)\bigr)^2
	=t^2+2tq(u_1,u_2)+q(u_1,u_2)^2.\numberthis\label{eq:quadratic-diagonal-corner}
\end{align*}
For $k\ge2$, Lemma~\ref{lem:polynomial-evaluation} and Proposition~\ref{prop:cpp-plane} represent $t^2$ and $q^2$, respectively, with at most two hidden layers. Thus, on $t>0$, we only need to investigate
\begin{align*}
	F(u_1,u_2,t)=tq(u_1,u_2)\in\CPP_2(\R^3).\numberthis\label{eq:positive-obstruction-target}
\end{align*}
We compare the one-sided directional derivatives of $F$ at two points on the $t$-axis. Their difference rules out a representation with two hidden layers near every nontrivial segment of the axis.

\subsubsection{One-sided directional derivatives}
\label{sec:quotient-tangents}

When the limit exists, write the one-sided directional derivative of $f$ at $\bm x$ in the direction $\bm h$ as
\begin{align*}
 \tau_{\bm x}f(\bm h)
 =D^+f(\bm x;\bm h)
 =\lim_{\varepsilon\downarrow0}
   \frac{f(\bm x+\varepsilon\bm h)-f(\bm x)}{\varepsilon}.\numberthis\label{eq:directional-derivative}
\end{align*}

Let $f\in\CPP_k(D)$ and $\bm x\in\operatorname{int}D$. Then $\tau_{\bm x}f$ is positively homogeneous and belongs to $\CPP_1(\R^d)$ \cite[Proposition~4.1.3]{Scholtes2012}. Moreover, $f$ admits the first-order expansion
\begin{align*}
f(\bm x+\bm h)=f(\bm x)+\tau_{\bm x}f(\bm h)+O(\|\bm h\|^2)
,\qquad\bm h\to\bm0.\numberthis\label{eq:cpp-directional-expansion}
\end{align*}
To see this, note that every sufficiently short ray segment from $\bm x$ lies in the closure of an incident cell. Taylor expansion of the corresponding polynomial gives \eqref{eq:cpp-directional-expansion}. The remainder is uniform in direction because the finitely many Hessians are bounded near $\bm x$. For the function $F$ in \eqref{eq:positive-obstruction-target}, at $\bm x_t=(0,0,t)$ we obtain
\begin{align*}
 F(\bm x_t+\bm h)-F(\bm x_t)
 =tq(h_1,h_2)
  +h_3q(h_1,h_2)=\tau_{\bm x_t}F(\bm h) + O(\|\bm h\|^2).\numberthis\label{eq:corner-tangent}
\end{align*}

\begin{lemma}[One-sided directional derivatives of positive-power networks]\label{lem:network-tangents}
Let $d,k\ge1$, $L\in\Nzero$, and $N\in\fnn^+_{L,k}(\R^d)$. At every $\bm x\in\R^d$, the expansion \eqref{eq:cpp-directional-expansion} holds with $f=N$, and $\tau_{\bm x}N$ has a representation in $\fnn^+_{L,1}(\R^d)$ with all biases zero.
\end{lemma}
\begin{proof}
We induct on $L$. At $L=0$, $N$ is affine and $N(\bm x+\bm h)-N(\bm x)=\bm W^{(0)}\bm h$. For $L\ge1$, write the last layer of \eqref{eq:network} as
\begin{align*}
 N=b^{(L)}+\sum_{i=1}^{m_{L-1}}\sum_{r=1}^k a_{ir}\varrho_r(z_i),
 \qquad z_i\in\fnn^+_{L-1,k}(\R^d),
\end{align*}
where $z_i$ is the $i$th component of $\bm z^{(L-1)}$. Set $c_i=z_i(\bm x)$ and $u_i=\tau_{\bm x}z_i$. By the induction hypothesis, each $u_i$ has a bias-free representation in $\fnn^+_{L-1,1}(\R^d)$ and $z_i(\bm x+\bm h)=c_i+u_i(\bm h)+O(\|\bm h\|^2)$.

For fixed $z$ and $s\to0$, we have
\begin{align*}
 \varrho_r(z+s)=\varrho_r(z)+\tau_{z}\varrho_r(s)+O(s^2),
 \qquad
 \tau_{z}\varrho_r(s)=
 \begin{cases}
   \varrho_r'(z)s,&z\ne0,\\
   \varrho_1(s),&z=0,\ r=1,\\
   0,&z=0,\ r\ge2.
 \end{cases}\numberthis\label{eq:activation-first-order}
\end{align*}
Since $u_i(\bm h)=O(\|\bm h\|)$ and $\tau_{c_i}\varrho_r$ is Lipschitz, substitution in the last layer gives
\begin{align*}
 N(\bm x+\bm h)-N(\bm x)=U(\bm h)+O(\|\bm h\|^2),
 \qquad
 U(\bm h)=\sum_{i,r}a_{ir}\,\tau_{c_i}\varrho_r\bigl(u_i(\bm h)\bigr).
\end{align*}
Each $\tau_{c_i}\varrho_r$ is linear or equals $\varrho_1$. Since $s=\varrho_1(s)-\varrho_1(-s)$, a bias-free ReLU layer realizes the sum defining $U$. Thus $U$ is positively homogeneous and has a bias-free representation with $L$ hidden layers. Taking $\bm h=\varepsilon\bm v$, dividing by $\varepsilon$ and letting $\varepsilon\downarrow0$ gives $\tau_{\bm x}N(\bm v)=U(\bm v)$.
\end{proof}

\subsubsection{Facewise rigidity}
\label{sec:local-rigidity}

For $f\in\fnn^+_{2,k}(\R^d)$, Lemma~\ref{lem:network-tangents} gives $\tau_{\bm x}f\in\fnn^+_{2,1}(\R^d)$ at every point $\bm x$. If $f$ is a CPP function on an open set $U$, the following theorem shows that $\tau_{\bm x}f-\tau_{\bm y}f\in\fnn^+_{1,1}(\R^d)$ whenever $\bm x$ and $\bm y$ lie in the same connected component of $\relint S\cap U$ for a face $S$.

\begin{theorem}[Facewise rigidity of one-sided directional derivatives]
\label{prop:local-cpp-rigidity}
Let $U\subseteq\R^d$ be open, and let $f$ be a CPP function on $U$ with respect to a finite polyhedral complex covering $U$. Suppose $f=N$ on $U$ for some $N\in\fnn^+_{2,k}(\R^d)$, $k\ge1$. If $\bm x,\bm y$ lie in the same connected component of $\relint S\cap U$ for a face $S$ of the complex, then
\begin{align*}
 \tau_{\bm x}f(\bm h)-\tau_{\bm y}f(\bm h)
 =\ell(\bm h)+\sum_{\nu=1}^m c_\nu|\bm a_\nu\cdot\bm h|
 ,\qquad\bm h\in\R^d\numberthis\label{eq:face-rigidity}
\end{align*}
where $\ell$ is a linear form, $c_\nu\in\R$ and $\bm a_\nu\in\R^d$. In particular, $\tau_{\bm x}f-\tau_{\bm y}f\in\fnn^+_{1,1}(\R^d)$.
\end{theorem}

Appendix~\ref{app:face-rigidity} proves the theorem. The restriction in \eqref{eq:face-rigidity} is automatic at vertices and on faces of codimension zero or one. At a vertex the two base points coincide. On a full-dimensional cell the directional derivative is linear. On a facet, the two adjacent polynomial pieces have the same tangential derivative. Thus for a fixed unit normal $\bm n$ to the facet,
\begin{align*}
 \tau_{\bm x}f(\bm h)
 =\ell_{\bm x}(\bm h)+c_{\bm x}|\bm n\cdot\bm h|,\numberthis\label{eq:facet-tangent-form}
\end{align*}
where $\ell_{\bm x}$ is linear and $c_{\bm x}\in\R$. Subtracting the expressions at $\bm x$ and $\bm y$ gives \eqref{eq:face-rigidity}.

A nontrivial test of \eqref{eq:face-rigidity} therefore requires a positive-dimensional face of codimension at least two. The first such case occurs in dimension three, where the three polynomial pieces of $F$ in \eqref{eq:positive-obstruction-target} meet along the $t$-axis. By \eqref{eq:corner-tangent}, comparing the directional derivatives at two distinct points on this axis gives a nonzero multiple of $q$. Corollary~\ref{cor:positive-two-global} shows that this difference violates \eqref{eq:face-rigidity}.
\begin{corollary}[A local obstruction in dimension three]
\label{cor:positive-two-global}\label{prop:positive-two-lower}
For every $k\ge2$, the function $F$ in \eqref{eq:positive-obstruction-target} cannot agree with any $N\in\fnn^+_{2,k}(\R^3)$ on a neighbourhood of a nontrivial segment of the $t$-axis. Consequently, for $d\ge3$ and either $D=\R^d$ or $D=\overline\Omega$,
\begin{align*}
 \CPP_k(D)\not\subseteq\fnn^+_{2,k}(D).\numberthis\label{eq:positive-two-lower}
\end{align*}
\end{corollary}
\begin{proof}
For every $t\in\R$,
\begin{align*}
 F(u_1,u_2,t)=
 \begin{cases}
  0,    & u_1\le0,\quad u_2\le0,\\
  tu_1, & u_1\ge0,\quad u_1\ge u_2,\\
  tu_2, & u_2\ge0,\quad u_2\ge u_1.
 \end{cases}\numberthis\label{eq:obstruction-pieces}
\end{align*}
The three regions share the $t$-axis as a face. At distinct points $\bm x_s$ and $\bm x_t$ on the segment, \eqref{eq:corner-tangent} gives
\begin{align*}
 \tau_{\bm x_t}F(\bm h)-\tau_{\bm x_s}F(\bm h)
 =(t-s)q(h_1,h_2).\numberthis\label{eq:corner-tangent-difference}
\end{align*}
However, for $t\ne s$, the hyperplane argument in the proof of Proposition~\ref{prop:one-lower}, applied on the plane $h_3=0$, gives $\tau_{\bm x_t}F-\tau_{\bm x_s}F\notin\fnn^+_{1,1}(\R^3)$. Therefore \eqref{eq:corner-tangent-difference} contradicts \eqref{eq:face-rigidity}. For $d>3$, take $ F'(\bm u) = F(u_1, u_2, u_3)$ and use the same argument. For bounded $D$, translate a sufficiently short $t$-axis segment into an interior ball and the same contradiction applies.
\end{proof}

Combining Proposition~\ref{prop:cpp-three} with Corollary~\ref{cor:positive-two-global} gives $L_{\CPP}^{+}(D;k)=3$ for $d\ge3$ and $k\ge2$. Together with the two-layer cases established in Section~\ref{sec:two-layer-cases}, this completes the proof of \eqref{eq:depth-positive-cpp}.

\subsection{Uniform quotient bound}
\label{sec:uniform-tangents}

The right-hand side of \eqref{eq:face-rigidity} is the sum of a linear form and an even function. Passing to the quotient by these functions gives a second obstruction on $\R^d$.

Let $\mathcal H_d$ be the space of continuous functions $u\colon\R^d\to\R$ satisfying $u(t\bm h)=t u(\bm h)$ for every $t\ge0$ and $\bm h\in\R^d$. Equip it with the norm
\begin{align*}
 \|u\|_{\mathrm{hom}}
 =\sup_{\bm h\ne\bm0}\frac{|u(\bm h)|}{\|\bm h\|}
 =\sup_{\|\bm h\|=1}|u(\bm h)|.\numberthis\label{eq:homogeneous-norm}
\end{align*}
Let
\begin{align*}
 \mathcal L_d=\{\bm{h}\mapsto\bm{a}\cdot\bm{h}:\bm{a}\in\R^d\},
 \qquad
 \mathcal E_d=\{u\in\mathcal H_d:u(-\bm h)=u(\bm h)
                    \text{ for every }\bm h\in\R^d\}.\numberthis\label{eq:tangent-even-linear-spaces}
\end{align*}
For $u\in\mathcal H_d$, let $[u]$ denote its class in the quotient space $\mathcal Q_d=\mathcal H_d/(\mathcal E_d+\mathcal L_d)$. Under the hypotheses of Theorem~\ref{prop:local-cpp-rigidity}, $[\tau_{\bm x}f]$ is constant on each connected component of $\relint S\cap U$. The quotient norm can be computed from the odd part of $u$ by
\begin{align*}
 \|[u]\|_{\mathcal Q_d}
 =\operatorname{dist}_{\mathrm{hom}}(u,\mathcal E_d+\mathcal L_d)
 =\inf_{\ell\in\mathcal L_d}
   \left\|\frac{u(\cdot)-u(-\cdot)}2-\ell\right\|_{\mathrm{hom}}.\numberthis\label{eq:tangent-quotient-identity}
\end{align*}
Taking the odd part of $v-e$ gives $v_{\mathrm{odd}}$ and cannot increase the norm. Equality is attained when $e$ is the even part of $v$, so
\begin{gather*}
 \inf_{e\in\mathcal E_d}\|v-e\|_{\mathrm{hom}}
 =\|v_{\mathrm{odd}}\|_{\mathrm{hom}}
 ,\qquad v\in\mathcal H_d,\numberthis\label{eq:odd-part-distance}
\end{gather*}
where $v_{\mathrm{odd}}=(v(\cdot)-v(-\cdot))/2$. Applying \eqref{eq:odd-part-distance} to $v=u-\ell$ gives \eqref{eq:tangent-quotient-identity} since $\ell$ is odd.

For a function whose one-sided directional derivatives belong to $\mathcal H_d$, define
\begin{align*}
 \mathfrak M(f)
 =\sup_{\bm x\in\R^d}\bigl\|[\tau_{\bm x}f]\bigr\|_{\mathcal Q_d}
 =\sup_{\bm x\in\R^d}
   \operatorname{dist}_{\mathrm{hom}}(\tau_{\bm x}f,\mathcal E_d+\mathcal L_d).\numberthis\label{eq:tangent-modulus}
\end{align*}
We show that for $N\in\fnn^+_{2,k}(\R^d)$, $\mathfrak M(N)$ will be bounded by its parameters.

\begin{proposition}[Uniform quotient bound for one-sided directional derivatives]\label{prop:two-tangent-bound}
Let $k\ge1$ and $N\in\fnn^+_{2,k}(\R^d)$. There is a constant $C_N<\infty$ such that
\begin{align*}
 \bigl\|[\tau_{\bm x}N]\bigr\|_{\mathcal Q_d}\le C_N
 ,\qquad\bm x\in\R^d.\numberthis\label{eq:uniform-quotient-bound}
\end{align*}
In the notation of \eqref{eq:network}, the constant can be chosen so that
\begin{align*}
 \mathfrak M(N)\le C_N\le\frac14
 \|\bm{W}_1^{(2)}\|_2\,
 \|\bm{W}_1^{(1)}\|_F\,\|\bm{W}^{(0)}\|_F,\numberthis\label{eq:tangent-parameter-bound}
\end{align*}
where $\|\cdot\|_F$ denotes the Frobenius norm and $\|\cdot\|_2$ the Euclidean norm of the output row.
\end{proposition}

The proof is given in Appendix~\ref{app:uniform-bound}. To recover the full-space lower bound in Corollary~\ref{cor:positive-two-global} from Proposition~\ref{prop:two-tangent-bound}, consider the linear functional on $\mathcal H_3$ given by
\begin{align*}
 \Lambda(u)=u(\bm e_1)-u(-\bm e_1)+u(\bm e_2)-u(-\bm e_2)
 -u(\bm e_1+\bm e_2)+u(-\bm e_1-\bm e_2).\numberthis\label{eq:tangent-stencil}
\end{align*}
The functional vanishes on $\mathcal E_3+\mathcal L_3$. Thus for every $v$ in this subspace, the triangle inequality gives
\begin{align*}
 |\Lambda(u)|=|\Lambda(u-v)|\le 2(2+\sqrt2)\|u-v\|_{\mathrm{hom}}.
\end{align*}
Taking the infimum over $v$ gives $|\Lambda(u)|\le 2(2+\sqrt2)\|[u]\|_{\mathcal Q_3}$. By \eqref{eq:corner-tangent}, $\tau_{\bm x_t}F$ is the function $tq:\bm h\mapsto tq(h_1,h_2)$, so \eqref{eq:tangent-stencil} gives $\Lambda(tq)=t$. Hence
\begin{align*}
 \bigl\|[\tau_{\bm x_t}F]\bigr\|_{\mathcal Q_3}
 \ge\frac{|t|}{2(2+\sqrt2)}.\numberthis\label{eq:positive-modulus-lower}
\end{align*}
Letting $|t|\to\infty$ gives $\mathfrak M(F)=\infty$, in contradiction with \eqref{eq:uniform-quotient-bound} for any realization on $\R^3$ with two hidden layers. This argument fails on a bounded axis segment, because \eqref{eq:positive-modulus-lower} only gives a finite lower bound on bounded $D$. The local argument in Corollary~\ref{cor:positive-two-global} is needed there.

\begin{remark}[The uniform bound from facewise rigidity]
If a positive-power network $N$ with two hidden layers represents a CPP function on $\R^d$, then \eqref{eq:face-rigidity} makes $[\tau_{\bm x}N]$ constant on the relative interior of each face of a finite polyhedral complex refining the target partition. The largest of these finitely many quotient norms gives a bound in \eqref{eq:uniform-quotient-bound}.
\end{remark}

\section{Depth bounds with \texorpdfstring{$\bm{\relu^0}$}{ReLU0}}\label{sec:step-thresholds}
Let $d\ge2$ and $k\ge1$. On bounded domains, $\relu^0$ allows a two-layer network to select the polynomial on each cell. On $\R^d$ with $k\ge2$, Propositions~\ref{prop:one-lower} and~\ref{prop:pp-three} give $2\le L_{\PP}^{0}(\R^d;k)\le3$. Growth along unbounded faces determines when a third layer is necessary in \eqref{eq:depth-global-cpp-step} and \eqref{eq:depth-global-pp-step}.

\subsection{Bounded domains and the degree-one case}\label{sec:bounded-step}
\paragraph{Bounded domains.}
Combining the following construction with Proposition~\ref{prop:one-lower} gives \eqref{eq:depth-bounded-step}.

\begin{proposition}[Two-layer bounded-domain representation]
\label{prop:bounded-step-upper}
Let $d,k\ge1$. Then
\begin{align*}
 \CPP_k(\overline\Omega)\subsetneq\PP_k(\overline\Omega)
 \subseteq\fnn^0_{2,k}(\overline\Omega).\numberthis\label{eq:bounded-step-upper}
\end{align*}
More precisely,
\begin{align*}
 \PP_k(\overline\Omega)\subseteq
 \mathrm{MLP}(\{\varrho_0,\varrho_1\}\to\varrho_k;\overline\Omega).\numberthis\label{eq:bounded-step-mlp}
\end{align*}
\end{proposition}
\begin{proof}
Given $f\in\PP_k(\overline\Omega)$, triangulate its polyhedral partition. For each simplex $S$ of any dimension, $\relint S$ lies in a single cell of the partition, so $f|_{\relint S}$ is polynomial of degree at most $k$. Hu, Jin, and Xu~\cite[Theorem~8]{HuJinXu2026} give a network with the stated activations that realizes these polynomial pieces pointwise.
\end{proof}
\paragraph{Degree one on the full space.}
We now prove the $k=1$ cases of \eqref{eq:depth-global-cpp-step} and \eqref{eq:depth-global-pp-step} for $d\ge2$. For $\CPP_1(\R^d)$, \eqref{eq:cpwl-upper} and Proposition~\ref{prop:one-lower} give $L_{\CPP}^0(\R^d;1)=2$. For $\PP_1(\R^d)$, we prove that every depth $L\ge2$ realizes the space $\mathcal S_d$ defined in \eqref{eq:stable-affine-space}, then exhibit a function outside it.
\begin{proposition}[The degree-one network space on $\R^d$]\label{prop:step-infinite}
For $d\ge2$ and $L\ge2$,
\begin{gather*}
 \fnn^0_{L,1}(\R^d)
 =\mathrm{MLP}(\{\varrho_0,\varrho_1\}\to\varrho_1;\R^d)
 =\mathcal S_d.\numberthis\label{eq:stable-affine-network}
\end{gather*}
Therefore, at depth $L$ all $\relu^0$ units may be confined to the first layer.
\end{proposition}

\begin{proof}
We first prove $\fnn^0_{L,1}(\R^d)\subseteq\mathcal S_d$. Given $N\in\fnn^0_{L,1}(\R^d)$ as in \eqref{eq:network}, set its $\relu^0$ weights to zero to obtain a ReLU network $g$. Both start from $\bm u^{(0)}=\bm z^{(0)}=\bm W^{(0)}\bm x+\bm b^{(0)}$. For $1\le j\le L$,
\begin{align*}
 \bm z^{(j)}&=\bm W_0^{(j)}\varrho_0(\bm z^{(j-1)})
             +\bm W_1^{(j)}\varrho_1(\bm z^{(j-1)})+\bm b^{(j)},& N=\bm z^{(L)},\\
 \bm u^{(j)}&=\bm W_1^{(j)}\varrho_1(\bm u^{(j-1)})+\bm b^{(j)},& g=\bm u^{(L)}.\numberthis\label{eq:step-removal-recursions}
\end{align*}
Write $\delta_j=\sup_{\bm x\in\R^d}\|\bm z^{(j)}(\bm x)-\bm u^{(j)}(\bm x)\|_\infty$. Since $|\varrho_0|\le1$ and $\varrho_1$ is $1$-Lipschitz, we obtain
\begin{gather*}
 \delta_0=0,\qquad
 \delta_j\le\|\bm W_0^{(j)}\|_\infty+\|\bm W_1^{(j)}\|_\infty\,\delta_{j-1}.\numberthis\label{eq:step-removal-error}
\end{gather*}
Thus $\sup_{\bm x}|N(\bm x)-g(\bm x)|=\delta_L<\infty$. Since $N-g$ is bounded and in $\PP_1(\R^d)$ and $g\in\CPP_1(\R^d)$, we obtain $N=g+(N-g)\in\mathcal S_d$.

Conversely, take $f=g+b\in\mathcal S_d$, where $g\in\CPP_1(\R^d)$ and $b\in\PP_1(\R^d)$ is bounded. Choose $M>\sup_{\bm x}|b(\bm x)|$. On each cell $Q$ of a partition for $b$, write $b=p_Q$ with $p_Q$ affine. Define
\begin{gather*}
c_Q=-M+\varrho_1(p_Q+M)-\varrho_1(p_Q-M).\numberthis\label{eq:clipped-cell-polynomial}
\end{gather*}
The function in \eqref{eq:clipped-cell-polynomial} agrees with $p_Q$ on $Q$ and satisfies $|c_Q|\le M$ everywhere. Using the affine conditions $e_j=0$ and $\ell_i>0$ defining $Q$ in \eqref{eq:polyhedral-cell}, set
\begin{gather*}
 V_Q=\sum_j\bigl(\varrho_0(e_j)+\varrho_0(-e_j)\bigr)
       +\sum_i\bigl(1-\varrho_0(\ell_i)\bigr).\numberthis\label{eq:cell-violation-count}
\end{gather*}
The two sums count the conditions $e_j\ne0$ and $\ell_i\le0$, respectively. Thus \eqref{eq:cell-violation-count} gives $V_Q=0$ on $Q$ and $V_Q\ge1$ off $Q$. Then it is easy to verify that
\begin{gather*}
 p_Q\mathbf1_Q=\varrho_1(c_Q-MV_Q)-\varrho_1(-c_Q-MV_Q).\numberthis\label{eq:bounded-cell-localization}
\end{gather*}
Since $b=\sum p_Q\mathbf1_Q$, summing over $Q$ gives $b\in \mathrm{MLP}(\{\varrho_0,\varrho_1\}\to\varrho_1;\R^d)$. By \eqref{eq:cpwl-upper}, $g\in\fnn^+_{2,1}(\R^d)$ and hence $g\in \mathrm{MLP}(\{\varrho_0,\varrho_1\}\to\varrho_1;\R^d)$. So for $L\ge2$
\begin{gather*}
 \mathcal S_d
 \subseteq\mathrm{MLP}(\{\varrho_0,\varrho_1\}\to\varrho_1;\R^d)
 \subseteq\fnn^0_{L,1}(\R^d).\numberthis\label{eq:stable-affine-upper}
\end{gather*}
\end{proof}

\begin{corollary}[A global increment bound]\label{cor:step-relu-increment}
For each $N\in\mathcal S_d$ there are constants $A,B\ge0$ such that
\begin{align*}
 |N(\bm x)-N(\bm y)|\le A\|\bm x-\bm y\|_\infty+B
 ,\qquad\bm x,\bm y\in\R^d.\numberthis\label{eq:step-relu-increment-bound}
\end{align*}
In particular, $x_1\varrho_0(x_2)\in\PP_1(\R^d)\setminus\mathcal S_d$ for $d\ge2$, so no finite $\relu^0$/ReLU network realizes it.
\end{corollary}
\begin{proof}
Write $N=g+b$ as in \eqref{eq:stable-affine-space}. Take $A$ to be a Lipschitz constant of $g$ for the $\infty$-norm and $B=2\sup_{\bm x}|b(\bm x)|$. At $t\bm e_1\pm\bm e_2$ the function $x_1\varrho_0(x_2)$ has difference $t$, while the two points remain at distance two.
\end{proof}

\subsection{Transverse growth along a ray}
\label{sec:transverse-rank}

To distinguish depths two and three, we evaluate the network along a perturbed ray. If it represents the target, their coefficients of $t$ must agree for every transverse displacement.

\subsubsection{Coefficient bounds for two-layer networks}
\label{sec:transverse-coefficients}

Let $\bm x_t=\bm b+t\bm v$, where $\bm b,\bm v\in\R^d$. For $n\ge1$ and a linear map $\bm E:\R^n\to\R^d$, consider the paths
\begin{align*}
 \bm x(t,\bm h)=\bm x_t+t^{-s}\bm E\bm h,\qquad s\in\Nzero.\numberthis\label{eq:transverse-path}
\end{align*}
For fixed $\bm h$, let $[t^q]$ denote the coefficient of $t^q$ in a Laurent polynomial, taking this coefficient to be zero if the power is absent. We measure its dependence on $\bm h$ using sums of functions of at most $r$ linear forms. For $n,r\ge1$, set
\begin{align*}
 \mathcal R_r^n
 =\operatorname{span}\{g(\bm A\,\cdot):
       \bm A\in\R^{r\times n},\,
       g:\R^r\to\R\text{ locally bounded and Borel}\},
 \ \mathcal R_0^n=\operatorname{span}\{1\}.\numberthis\label{eq:ridge-sum-space}
\end{align*}

\begin{theorem}[Restriction on transverse growth]
\label{prop:transverse-rank}
Let $d,n,k\ge1$ and $N\in\fnn^0_{2,k}(\R^d)$. For every $s\in\Nzero$ and fixed $\bm h$, $N(\bm x(t,\bm h))$ in \eqref{eq:transverse-path} agrees with a Laurent polynomial in $t$ for all sufficiently large $t$. If $s\ge k-2$, then for every positive integer $q$,
\begin{align*}
 [t^q]N(\bm x(t,\cdot))\in
 \begin{cases}
  \mathcal R_k^n,     & s=k-2 \text{ and } q=1,\\
  \mathcal R_{k-1}^n, & \text{otherwise}.
 \end{cases}\numberthis\label{eq:transverse-rank-bound}
\end{align*}
The functions $g$ in these decompositions can be chosen as PP functions.
\end{theorem}

Intuitively, once the preactivation signs stabilize along a perturbed ray, expanding the polynomial branches of degree at most $k$ gives each positive-power coefficient as a sum of terms involving only a few linear forms in $\bm h$.

\begin{proof}
For $1\le\nu\le m_0$, define the linear form $\ell_\nu(\bm h)=(\bm W^{(0)}\bm E\bm h)_\nu$. Along \eqref{eq:transverse-path}, each first-layer preactivation has the form $z^{(0)}_\nu(\bm x(t,\bm h))=\alpha_\nu t+\beta_\nu+t^{-s}\ell_\nu(\bm h)$. For fixed $\bm h$, a preactivation that is not identically zero in $t$ eventually has the sign of its leading Laurent coefficient. Each $\varrho_r(z^{(0)}_\nu)$ therefore agrees eventually with either zero or $(\alpha_\nu t+\beta_\nu+t^{-s}\ell_\nu(\bm h))^r$. By \eqref{eq:network}, for sufficiently large $t$, the second-layer preactivations have the expansion
\begin{align*}
 \bm z^{(1)}(\bm x(t,\bm h))
 =\bm b^{(1)}+\sum_{r=0}^k\bm W_r^{(1)}
     \varrho_r\bigl(\bm z^{(0)}(\bm x(t,\bm h))\bigr)
 =\sum_{\substack{i,j\ge0\\i+j\le k}}\bm c_{ij}(\bm h)\,t^{i-js}.
\end{align*}
Each component is eventually a Laurent polynomial because $s\in\Nzero$, so its sign also stabilizes. Applying \eqref{eq:network} once more shows that the output $N$ also agrees with a Laurent polynomial for all sufficiently large $t$.

Now assume $s\ge k-2$ and fix a second-layer preactivation $z=z^{(1)}_\mu$. $\varrho_0(z^{(0)}_\nu)$ is eventually constant in $t$. For $r>0$, the terms $\varrho_r(z^{(0)}_\nu)$ with $\alpha_\nu<0$ eventually vanish, and those with $\alpha_\nu=0$ are eventually polynomials in $t^{-s}$. Thus only the terms with $\alpha_\nu>0$ can contribute positive powers of $t$. For these terms the expansion is
\begin{align*}
 \varrho_r(z^{(0)}_\nu)
 =(\alpha_\nu t+\beta_\nu)^{r}+\sum_{j=1}^r\binom{r}{j}
   (\alpha_\nu t+\beta_\nu)^{r-j}t^{-js}\ell_\nu(\bm h)^j.
\end{align*}
The first term is independent of $\bm h$. For $j\ge1$, the largest possible exponent in the summation is $r-j-js\le k-1-s\le1$. A positive exponent thus requires $s=k-2$, $r=k$ and $j=1$, and its term is $k\alpha_\nu^{k-1}\ell_\nu(\bm h)t$. Collecting powers across these terms gives
\begin{align*}
 z(\bm x(t,\bm h))=H(t)+t\ell_0(\bm h)+R(t,\bm h).\numberthis\label{eq:transverse-first-expansion}
\end{align*}
The polynomial $H$ collects the powers of degree at least two and is independent of $\bm h$. The coefficient $\ell_0$ is affine in $\bm h$ when $s=k-2$ and constant when $s\ge k-1$. Since $z_\nu^{(0)}$ depends on $\bm h$ only through $\ell_\nu(\bm h)$, the remaining terms have the finite expansion
\begin{align*}
 R(t,\bm h)=\sum_{\lambda\le0}\sum_{\nu=1}^{m_0}
 t^\lambda g_{\lambda,\nu}\bigl(\ell_\nu(\bm h)\bigr),\numberthis\label{eq:transverse-remainder}
\end{align*}
with univariate PP functions $g_{\lambda,\nu}$.

Fix $1\le r\le k$ and $q\ge1$. We show that
\begin{align*}
 [t^q]\varrho_r(z)
 =\sum_{j=1}^{J}g_j\bigl((\ell_i(\bm h))_{i\in I_j}\bigr),
 \qquad I_j\subseteq\{0,1,\ldots,m_0\},\numberthis\label{eq:transverse-unit-coefficient}
\end{align*}
where $g_j$ is a PP function and $|I_j|\le r$ if $s=k-2$ and $q=1$, while $|I_j|\le r-1$ otherwise.

\begin{itemize}
\item Suppose $H\equiv0$. In \eqref{eq:transverse-first-expansion}, $z$ eventually has the sign of $\ell_0(\bm h)$ when this coefficient is nonzero, and otherwise $z$ remains bounded. Hence
	\begin{align*}
	[t^q]\varrho_r(z)=\mathbf1_{\{\ell_0(\bm h)>0\}}\,[t^q]z^r.
	\end{align*}
In the binomial term $\binom{r}{b}(t\ell_0(\bm h))^bR^{r-b}$, choose a summand with indices $(\lambda_i,\nu_i)$ from each factor of $R$. For a contribution to $[t^q]z^r$, we must have $q=b+\sum_{i=1}^{r-b}\lambda_i$. Since $\lambda_i\le0$, this gives $b\ge q\ge1$, so $\mathbf1_{\{\ell_0>0\}}\ell_0(\bm h)^b=\varrho_1(\ell_0(\bm h))^b$. Thus $[t^q]\varrho_r(z)$ is a sum of terms of the form
	\begin{align*}
		\binom{r}{b}\varrho_1(\ell_0(\bm h))^b
		\prod_{i=1}^{r-b}g_{\lambda_i,\nu_i}\bigl(\ell_{\nu_i}(\bm h)\bigr),
		\qquad q=b+\sum_{i=1}^{r-b}\lambda_i.
	\end{align*}

The $r-b$ factors from $R$ use at most $r-b$ linear forms. The factor $\varrho_1(\ell_0(\bm h))^b$ uses at most one additional linear form when $s=k-2$ and is constant when $s\ge k-1$. Since $1\le q\le b$, the term can use $r$ forms only if $b=q=1$ and $s=k-2$.

\item If $H$ is nonzero, its leading term determines the eventual sign of $z$, since $H$ has degree at least two. A negative leading coefficient gives zero. Otherwise $\varrho_r(z)=z^r$ for large $t$. Each product in $z^r$ containing a factor of $H$ uses at most $r-1$ forms, and the products without $H$ obey the preceding count with $\ell_0(\bm h)^b$ in place of $\varrho_1(\ell_0(\bm h))^b$.
\end{itemize}

The output bias and the second-layer $\relu^0$ units contribute only to the constant coefficient. Summing \eqref{eq:transverse-unit-coefficient} with the output weights in \eqref{eq:network} gives \eqref{eq:transverse-rank-bound}.
\end{proof}

\subsubsection{Depth lower bounds on the full space}
\label{sec:global-depth-lower}

We now apply Theorem~\ref{prop:transverse-rank} to two targets. Set $n=d-1$. For $\bm x=(x_0,\ldots,x_n)\in\R^d$, define
\begin{align*}
 G_{d,k}(\bm x)=\max\{0,x_0,\ldots,x_n\}^k,\qquad
 H_n(\bm x)=x_0\prod_{i=1}^n\varrho_0(x_i).\numberthis\label{eq:step-test-target}
\end{align*}
Here $G_{d,k}\in\CPP_k(\R^d)$ extends the quadratic maximum in \eqref{eq:quadratic-max-target}, and $H_n\in\PP_1(\R^d)$ extends the jump in Corollary~\ref{cor:step-relu-increment}. We evaluate $G_{d,k}$ and $H_n$ along the respective paths
\begin{align*}
 \begin{aligned}
 \bm x_G(t,\bm h)&=t(1,\ldots,1)+t^{2-k}(0,\bm h) && (k\ge2),\\
 \bm x_H(t,\bm h)&=t(1,0,\ldots,0)+t^{1-k}(0,\bm h) && (k\ge1).
 \end{aligned}\numberthis\label{eq:arity-path}
\end{align*}
The unperturbed ray for $G_{d,k}$ is the positive diagonal, where all $n+1$ coordinates attain the maximum. For $H_n$ it is the positive $x_0$-axis, where the $n$ hyperplanes $x_1=0,\ldots,x_n=0$ meet. In each case, varying $\bm h$ moves the path into different regions of the target. Set
\begin{align*}
 q_n(\bm h)=\max\{0,h_1,\ldots,h_n\},\qquad
 P_n(\bm h)=\prod_{i=1}^n\varrho_0(h_i).\numberthis\label{eq:transverse-test-coefficients}
\end{align*}
Substituting \eqref{eq:arity-path} into \eqref{eq:step-test-target} gives, for fixed $\bm h$ as $t\to\infty$,
\begin{align*}
 \begin{aligned}
 G_{d,k}(\bm x_G(t,\bm h))
   &=(t+t^{2-k}q_n(\bm h))^k=t^k+ktq_n(\bm h)+O_{\bm h}(1),\\
 H_n(\bm x_H(t,\bm h))&=tP_n(\bm h).
 \end{aligned}\numberthis\label{eq:arity-target-expansion}
\end{align*}

The coefficients of $t$ in \eqref{eq:arity-target-expansion} are $kq_n$ and $P_n$, respectively. The next lemma shows that neither coefficient is a sum of functions of fewer than $n$ linear forms.

\begin{lemma}[A distributional obstruction to ridge decompositions]
\label{lem:point-mass-obstruction}\label{lem:max-arity}
Let $u\in L^1_{\mathrm{loc}}(\R^n)$ satisfy $P(D)u=c\delta_0$ for a constant-coefficient differential operator $P(D)$ and $c\ne0$. If $u$ agrees almost everywhere with a function in $\mathcal R_r^n$, then $r\ge n$. In particular,
\begin{align*}
 q_n,P_n\notin\mathcal R_r^n ,\qquad 0\le r<n.\numberthis\label{eq:ridge-target-obstruction}
\end{align*}
\end{lemma}
\begin{proof}
Suppose, for contradiction, that for some $r<n$, $u$ has a representation as in \eqref{eq:ridge-sum-space},
\begin{align*}
 u(\bm h)=\sum_{\nu=1}^{M}g_\nu(\bm A_\nu\bm h)
 \quad(\text{a.e. }\bm h\in\R^n),\qquad \bm A_\nu\in\R^{r\times n}.\numberthis\label{eq:ridge-decomposition}
\end{align*}
Following the differential-operator argument in \cite[\S~3]{LinPinkus1994}, choose $\bm v_\nu\in\ker\bm A_\nu\setminus\{\bm0\}$ for each $\nu$. The $\nu$th summand is constant along $\bm v_\nu$, so we have $D_{\bm v_\nu}[g_\nu(\bm A_\nu\,\cdot)]=0$ in distributions. Hence the nonzero operator $Q(D)=\prod_\nu D_{\bm v_\nu}$ annihilates $u$. Commuting it with $P(D)$ gives $cQ(D)\delta_0=0$, contrary to the linear independence of the derivatives of $\delta_0$. So $u\notin\mathcal R_r^n$.

Since $P_n(\bm h)=\prod_{i=1}^n\mathbf1_{\{h_i>0\}}$ is a product of Heaviside functions, we have $\partial_1\cdots\partial_nP_n=\delta_0$. For $q_n$, take $\bm e=(1,\ldots,1)$ and set $m=\max_{1\le i\le n}h_i$. Along this direction $q_n(\bm h+t\bm e)=\max\{0,m+t\}$, whose derivative at $t=0$ is $1$ for $m>0$ and $0$ for $m<0$. Thus
\begin{align*}
 D_{\bm e}q_n(\bm h)=1-P_n(-\bm h),\qquad\text{a.e. }\bm h\in\R^n.\numberthis\label{eq:max-directional-step}
\end{align*}
Since $q_n$ is Lipschitz, the identity holds distributionally. Differentiating once in each coordinate gives
\begin{align*}
 D_{\bm e}\partial_1\cdots\partial_nq_n=(-1)^{n-1}\delta_0 .\numberthis\label{eq:max-dirac-identity}
\end{align*}
\end{proof}

A two-layer network representing either target must match its coefficient of $t$. By Theorem~\ref{prop:transverse-rank} and \eqref{eq:arity-target-expansion}, this requires $kq_n\in\mathcal R_k^n$ for $G_{d,k}$ and $P_n\in\mathcal R_{k-1}^n$ for $H_n$. Lemma~\ref{lem:point-mass-obstruction} with $n=d-1$ therefore gives the following lower bounds.

\begin{corollary}[Two-layer global CPP obstruction with $\bm{\relu^0}$]
\label{prop:continuous-step-lower}
Let $d\ge4$ and $2\le k\le d-2$. Then
\begin{align*}
 G_{d,k}\in\CPP_k(\R^d)\setminus\fnn^0_{2,k}(\R^d).\numberthis\label{eq:global-cpp-step-lower}
\end{align*}
\end{corollary}

\begin{corollary}[Two-layer global PP obstruction with $\bm{\relu^0}$]
\label{prop:step-two-lower}
For $d\ge2$ and $1\le k<d$,
\begin{align*}
 H_{d-1}\in\PP_k(\R^d)\setminus\fnn^0_{2,k}(\R^d).\numberthis\label{eq:global-pp-step-lower}
\end{align*}
\end{corollary}
Combining Corollaries~\ref{prop:continuous-step-lower} and~\ref{prop:step-two-lower} with the upper bounds in Propositions~\ref{prop:cpp-three} and~\ref{prop:pp-three}, we obtain optimal depth three for $\CPP_k(\R^d)$ when $2\le k<d-1$ and for $\PP_k(\R^d)$ when $2\le k<d$.

\begin{remark}[Choice of the transverse scale]
For $k\ge2$, the transverse perturbation of the positive diagonal changes $G_{d,k}$ by
\begin{align*}
	(t+t^{-s}q_n(\bm h))^k-t^k
	= k t^{k-1-s}q_n(\bm h)+O_{\bm h}(t^{k-2-2s}).\numberthis\label{eq:transverse-scale-expansion}
\end{align*}
To obtain a positive power of $t$ whose coefficient depends on $\bm h$, we need $k-1-s>0$. Among the integer scales $s\ge k-2$ allowed by Theorem~\ref{prop:transverse-rank}, this forces $s=k-2$. Then $q=1$ is the only such exponent, and \eqref{eq:transverse-rank-bound} gives the weaker constraint $kq_n\in\mathcal R_k^n$. For $H_n$, the coefficient of $t$ is $P_n(\bm h)$ for every $s\ge0$. We may therefore choose $s=k-1$ and obtain the stronger constraint $P_n\in\mathcal R_{k-1}^n$.
\end{remark}

\subsection{Two-layer constructions on the full space}
\label{sec:global-step-constructions}
To complete \eqref{eq:depth-global-cpp-step} and \eqref{eq:depth-global-pp-step} for $d,k\ge2$, we construct two-layer representations of $\CPP_k(\R^d)$ for $k\ge d-1$ and of $\PP_k(\R^d)$ for $k\ge d$. Proposition~\ref{prop:one-lower} gives the lower bound of two in both cases.

\subsubsection{CPP functions}
\label{sec:global-cpp-step}

\begin{proposition}[Two-layer global CPP representation with $\bm{\relu^0}$]
\label{prop:continuous-step-upper}
Let $d\ge2$ and $k\ge d-1$. Then
\begin{align*}
 \CPP_k(\R^d)\subseteq\fnn^0_{2,k}(\R^d).\numberthis\label{eq:global-cpp-step-upper}
\end{align*}
More precisely,
\begin{align*}
 \CPP_k(\R^d)\subseteq
 \mathrm{MLP}(\{\varrho_0,\ldots,\varrho_k\}
 \to\{\varrho_1,\ldots,\varrho_{d-1}\};\R^d).\numberthis\label{eq:global-cpp-step-mlp}
\end{align*}
\end{proposition}
\begin{proof}

By Theorem~\ref{lem:cpp-affine-max}, it suffices to represent $h^r$, where $h=\max\{0,\ell_1,\ldots,\ell_N\}$, $1\le N\le d$, and $1\le r\le k$. The first layer computes
\begin{align*}
 z_i=\varrho_r(\ell_i),\qquad
 b_{ij}=\varrho_0(\ell_i-\ell_j)\quad(i\ne j).\numberthis\label{eq:cpp-selector-outputs}
\end{align*}
For $N=1$, a second-layer ReLU transmits $z_1=h^r$. For $N\ge2$, select the smallest index attaining the maximum of $\ell_2,\ldots,\ell_N$ using the indicators
\begin{align*}
 I_i=\prod_{j=2}^{i-1}b_{ij}\prod_{j=i+1}^{N}(1-b_{ji}),
 \qquad 2\le i\le N.\numberthis\label{eq:cpp-selector-indicators}
\end{align*}
Comparing the selected maximum with $\ell_1$ gives
\begin{align*}
 h^r=\max_i z_i
    =z_1+\sum_{i=2}^{N}(z_i-z_1)b_{i1}I_i.\numberthis\label{eq:cpp-max-decomposition}
\end{align*}
To evaluate each summand using a power of degree $N-1$, use $b_{i1}\in\{0,1\}$ to write
\begin{align*}
 (z_i-z_1)b_{i1}I_i
 =b_{i1}(z_i-z_1)\prod_{j=2}^{i-1}(b_{ij}+b_{i1}-1)
                       \prod_{j=i+1}^{N}(b_{i1}-b_{ji})
 =b_{i1}\prod_{p=0}^{N-2}c_p,\numberthis\label{eq:cpp-selector-product}
\end{align*}
where, in \eqref{eq:cpp-selector-product}, $c_0=z_i-z_1$ and $c_1,\ldots,c_{N-2}$ are the factors in the two products, in the order shown. Since $\varrho_r$ is nondecreasing, all $c_p$ are nonnegative if $b_{i1}=1$ and nonpositive if $b_{i1}=0$. Thus every subset sum $a=\sum_{p\in S}c_p$ satisfies $b_{i1}a^{N-1}=\varrho_{N-1}(a)$. Multiplying the polarization identity \eqref{eq:cpp-max-polarization} by $b_{i1}$ gives
\begin{align*}
 (z_i-z_1)b_{i1}I_i
 =\frac1{(N-1)!}\sum_{S\subseteq\{0,\ldots,N-2\}}
   (-1)^{N-1-|S|}\varrho_{N-1}\!\left(\sum_{p\in S}c_p\right).\numberthis\label{eq:cpp-selector-polarization}
\end{align*}
Each $c_p$ is affine in the first-layer outputs and $N-1\le d-1\le k$. Together with a ReLU transmitting $z_1$, this realizes \eqref{eq:cpp-max-decomposition} in two layers.
\end{proof}

\subsubsection{PP functions}
\label{sec:global-pp-step}
By \eqref{eq:pp-cell-decomposition}, it suffices to represent $p\mathbf1_Q$ for $p\in\P_k(\R^d)$ and a polyhedral cell $Q$ of any dimension. After refining $Q$ into relative interiors of generalized simplices as in Appendix~\ref{app:cell-factorization}, we apply \eqref{eq:step-product-decomposition} on each piece to express $p\mathbf1_Q$ as a linear combination of products of $d$ factors, each affine in the first-layer outputs. Lemma~\ref{lem:polynomial-evaluation} evaluates each product with a single $\varrho_d$ layer.

\begin{proposition}[Two-layer global PP representation]\label{prop:step-upper}
Let $d\ge2$ and $k\ge d$. Then
\begin{align*}
 \PP_k(\R^d)\subseteq\fnn^0_{2,k}(\R^d).\numberthis\label{eq:global-pp-step-upper}
\end{align*}
More precisely,
\begin{align*}
 \PP_k(\R^d)\subseteq
 \mathrm{MLP}(\{\varrho_0,\ldots,\varrho_k\}\to\varrho_d;\R^d).\numberthis\label{eq:global-pp-step-mlp}
\end{align*}
\end{proposition}
The proof is given in Appendix~\ref{app:cell-factorization}.

\begin{remark}[Sharpness of the subscript $r$ in $\mathcal R_r^n$]
For $k\ge2$, Proposition~\ref{prop:continuous-step-upper} realizes $G_{k+1,k}$ in dimension $k+1$, and Proposition~\ref{prop:step-upper} realizes $H_{k-1}$ in dimension $k$, both with two hidden layers. At the respective scales $s=k-2$ and $s=k-1$, \eqref{eq:arity-target-expansion} and Lemma~\ref{lem:point-mass-obstruction} give
\begin{align*}
 \begin{aligned}
  \relax[t]G_{k+1,k}(\bm x_G(t,\cdot))&=kq_k
     \in\mathcal R_k^k\setminus\mathcal R_{k-1}^k,\\
  [t]H_{k-1}(\bm x_H(t,\cdot))&=P_{k-1}
     \in\mathcal R_{k-1}^{k-1}\setminus\mathcal R_{k-2}^{k-1}.
 \end{aligned}\numberthis\label{eq:transverse-rank-sharpness}
\end{align*}
These examples attain both bounds in \eqref{eq:transverse-rank-bound}.
\end{remark}

\section{Conclusion}\label{sec:conclusion}
We have determined the optimal hidden depths for exact representation of continuous and discontinuous piecewise polynomials on bounded polyhedral domains and on the full space. Every finite optimal depth is at most three. We have also characterized the exact output spaces of networks using ReLU, with or without threshold units, before a fixed final ReLU power. Within each of these prescribed families, every function realizable at any depth can be represented with at most three hidden layers.

These results also clarify how activation functions and the domain influence exact representation. The threshold activation $\relu^0$ can reduce the required depth even for continuous targets. On the full space, growing jumps along unbounded interfaces and transverse growth along rays impose additional restrictions that do not arise on bounded domains.

Although the output spaces of these two families do not expand beyond three hidden layers, deeper networks may still offer advantages in width and optimization. Our bounds for continuous finite element functions on a prescribed simplicial mesh raise the question of whether additional depth permits smaller widths on the same mesh. Architectures that realize the same function space at different depths also provide a setting for studying how the choice of parameterization affects the loss landscape and the convergence of training algorithms.

\section*{Statement of AI Use}
GPT 6.2 Astra developed the initial proofs of the structural results underlying our depth lower bounds (including Theorems~\ref{prop:local-cpp-rigidity} and~\ref{prop:transverse-rank}) and helped the authors derive the bounds on hidden-layer widths and the number of nonzero parameters in Proposition~\ref{prop:mesh-widths}. AI tools were also used to assist with the literature review and language editing. All proofs were subsequently reconstructed and verified by the authors. The authors take full responsibility for the content of this paper.

\appendix

\Needspace{7\baselineskip}
\section{Affine maxima and widths on simplicial meshes}\label{app:max-power}
\subsection{Decomposition into powers of affine maxima}\label{app:affine-max-decomposition}
Wang and Sun first express a function in $\CPP_1(\R^d)$ as a sum of affine maxima and then reduce the number of inputs in each maximum \cite[Theorem~1]{WangSun2005}. We use the same argument for powers of maxima. The following lemma gives the reduction step.

\begin{lemma}[Reduction by one affine input]\label{lem:cpp-one-input-reduction}
Let $M>d$ and $\ell_1,\ldots,\ell_M$ be affine functions on $\R^d$. Put $H=\max\{0,\ell_1,\ldots,\ell_M\}$. Suppose that for some $0\le p<M$, there are nonzero coefficients $\alpha_1,\ldots,\alpha_p$ and a constant $b$ satisfying
\begin{align*}
	\ell_M=b+\sum_{i=1}^p\alpha_i\ell_i,\qquad
	\alpha_1\ge\cdots\ge\alpha_p,\qquad
	\sum_{i=1}^p\alpha_i\le1.\numberthis\label{eq:cpp-ordered-relation}
\end{align*}
Then for every integer $k\ge1$ there is a finite sum
\begin{align*}
 H^k=\sum_\nu c_\nu
 \bigl(\max\{0,\ell_{\nu,1},\ldots,\ell_{\nu,M-1}\}\bigr)^{r_\nu},
 \qquad r_\nu\in\{1,\ldots,k\},\numberthis\label{eq:cpp-one-input-reduction}
\end{align*}
where $c_\nu\in\R$ and each $\ell_{\nu,j}$ is affine.
\end{lemma}
\begin{proof}
We prove \eqref{eq:cpp-one-input-reduction} by induction on $p$.
	\begin{itemize}
\item If $p=0$, then $\ell_M=b$. Put $c=\max\{0,b\}$ and $K=\max\{0,\ell_1-c,\ldots,\ell_{M-1}-c\}$. Then $H=c+K$, so
		\begin{align*}
			H^k=(c+K)^k=c^k+\sum_{r=1}^k\binom{k}{r}c^{k-r}K^r.
		\end{align*}
Rewriting $c^k$ as $c^k\max\{0,1,\dots,1\}$ gives the expression in \eqref{eq:cpp-one-input-reduction}. \item If $p=1$ and $\alpha_1=1$, the larger of $\ell_1$ and $\ell_M$ is $\ell_1+\max\{0,b\}$, so these two inputs reduce to one.

\item In the remaining cases $\alpha_p<1$, since \eqref{eq:cpp-ordered-relation} gives $p\alpha_p\le\sum_{i=1}^p\alpha_i\le1$. Define
		\begin{align*}
			\widetilde{\ell}_M=\frac{b+\sum_{i=1}^{p-1}\alpha_i\ell_i}{1-\alpha_p},
			\qquad
			\ell_M=\alpha_p\ell_p+(1-\alpha_p)\widetilde{\ell}_M.\numberthis\label{eq:cpp-new-affine-input}
\end{align*}
Write $\ell_{\widetilde M}=\widetilde{\ell}_M$. If $\alpha_p<0$, then $\widetilde\ell_M$ lies between $\ell_p$ and $\ell_M$ at every point. If $0<\alpha_p<1$, then $\ell_M$ lies between the other two. Denote the middle index by $m$ and the other two by $i,j$. With $I=\{1,\ldots,M-1\}\setminus\{p\}$, write
		\begin{align*}
			A_{j_1,\ldots,j_s}
			=\bigl(\max\{0,\ell_t:t\in I\cup\{j_1,\ldots,j_s\}\}\bigr)^k.
\end{align*}
Since $\ell_m$ lies between $\ell_i$ and $\ell_j$ at every point,
		\begin{align*}
			A_{i,j}+A_m=A_{i,m}+A_{m,j}.\numberthis\label{eq:cpp-wang-sun-pair}
\end{align*}
Indeed, either order of $\ell_i$ and $\ell_j$ gives the same two maxima on both sides. Since $A_{p,M}=H^k$, \eqref{eq:cpp-wang-sun-pair} expresses $H^k$ as a linear combination of $A_m$, $A_{p,\widetilde M}$, and $A_{M,\widetilde M}$. The first has $M-1$ affine inputs. The other two have $M$ inputs, including $\widetilde\ell_M$ and $\ell_1,\ldots,\ell_{p-1}$. By \eqref{eq:cpp-new-affine-input}, the coefficients of $\ell_1,\ldots,\ell_{p-1}$ in $\widetilde\ell_M$ satisfy
		\begin{align*}
			\alpha_i'=\frac{\alpha_i}{1-\alpha_p}\quad(1\le i<p),\qquad
			\sum_{i=1}^{p-1}\alpha_i'
			=\frac{\sum_{i=1}^p\alpha_i-\alpha_p}{1-\alpha_p}\le1.\numberthis\label{eq:cpp-shorter-relation}
\end{align*}
Division by $1-\alpha_p>0$ preserves the order and nonvanishing of the coefficients. Thus \eqref{eq:cpp-shorter-relation} gives the hypotheses in \eqref{eq:cpp-ordered-relation} with $p-1$ inputs in the dependence relation. The induction hypothesis reduces both remaining terms to $M-1$ affine inputs.
	\end{itemize}
\end{proof}

\begin{proof}[Theorem~\ref{lem:cpp-affine-max}]
\emph{1. Courant coordinates on the lifted fan.} Let $k\ge1$ and $f\in\CPP_k(\R^d)$. Fix a finite polyhedral partition on which $f$ is polynomial. Lift $f$ to the positive-height part of $\mathbb H:=\R^d\times\R_{\ge0}$ by
\begin{align*}
 F(\bm y,t)=t^k f(\bm y/t),\qquad t>0.\numberthis\label{eq:cpp-homogeneous-lift}
\end{align*}
Each hyperplane $\bm a\cdot\bm x+b=0$ of the partition lifts to $\bm a\cdot\bm y+bt=0$. Together with $t=0$ and the coordinate hyperplanes $y_j=0$, these divide $\mathbb H$ into cones contained in closed orthants. The cones and their faces form a fan, which is a polyhedral complex of cones with vertex at the origin. Barycentric subdivision gives a simplicial fan $\mathcal C$ covering $\mathbb H$ \cite[Theorem~4.10]{FeichtnerKozlov2004}.

Intersect the nonzero cones with the upper unit $\ell^1$-hemisphere $\mathbb S_+:=\mathbb S^d_{\ell^1}\cap\mathbb H$. Since $\|\bm y\|_1+t$ is linear on each orthant, these sections form a conforming triangulation $\mathcal T$ of $\mathbb S_+$ \cite[\S~2.2]{Ciarlet1978}. Each ray $\rho$ of $\mathcal C$ meets $\mathbb S_+$ at a unique vertex $\bm p_\rho$. The Courant function $\lambda_\rho$ is the continuous function on $\mathbb H$ that is linear on each cone and takes the vertex values \cite[\S~2.4]{KaruXiao2023}
\begin{align*}
 \lambda_\rho(\bm p_\eta)=\delta_{\rho\eta},\qquad\eta\in\mathcal R(\mathcal C).\numberthis\label{eq:courant-vertex-values}
\end{align*}
On $\mathbb S_+$, $\lambda_\rho$ is the nodal hat function at $\bm p_\rho$. For each $\sigma\in\mathcal C$, the generators of its rays $\mathcal R(\sigma)$ form a basis of its span, with nonnegative coordinates on $\sigma$ given by
\begin{align*}
 \bm z=\sum_{\rho\in\mathcal R(\sigma)}\lambda_\rho(\bm z)\,\bm p_\rho
 \quad(\bm z\in\sigma),\qquad
 \lambda_\rho|_\sigma=0\quad(\rho\notin\mathcal R(\sigma)).\numberthis\label{eq:cpp-ray-generators}
\end{align*}

\smallskip\noindent
\emph{2. Bernstein expansion of $F$ in Courant coordinates.} First we extend $F$ continuously to $t=0$. On the positive-height part of each full-dimensional cone $\sigma$, \eqref{eq:cpp-homogeneous-lift} gives $F(\bm y,t)=P_\sigma(\bm y,t) :=\sum_{|\bm\beta|\le k}a_{\sigma,\bm\beta}\bm y^{\bm\beta}t^{k-|\bm\beta|}$. On each bounded upper half-ball the finitely many $P_\sigma$ have a common gradient bound. Thus $F$ is uniformly continuous on each such half-ball and extends continuously to $t = 0$.

For a multi-index $\bm\alpha=(\alpha_\rho)_{\rho\in\mathcal R(\mathcal C)} \in\Nzero^{\mathcal R(\mathcal C)}$, write $\operatorname{supp}\bm\alpha=\{\rho\in\mathcal R(\mathcal C):\alpha_\rho>0\}$. Substituting \eqref{eq:cpp-ray-generators} into the homogeneous polynomial $P_\sigma$ on each full-dimensional cone $\sigma$ gives
\begin{align*}
 F|_\sigma(\bm z)
 =\sum_{\substack{|\bm\alpha|=k\\ \operatorname{supp}\bm\alpha\subseteq\mathcal R(\sigma)}}
   c_{\sigma,\bm\alpha}\prod_{\rho\in\mathcal R(\sigma)}
   \lambda_\rho|_\sigma(\bm z)^{\alpha_\rho}.\numberthis\label{eq:cpp-local-ray-monomials}
\end{align*}

Consider two full-dimensional cones $\sigma,\sigma'$ containing every ray in $\operatorname{supp}\bm\alpha$. Their common face $\gamma$ contains these rays. On $e=\gamma\cap\mathbb S_+$, the restrictions of \eqref{eq:cpp-local-ray-monomials} from both cones give $F|_e$. Only the hats indexed by rays of $\gamma$ contribute. Their monomials of total degree $k$ form the unscaled Bernstein basis of $\P_k(e)$ \cite[\S~2.2--2.3]{ArnoldFalkWinther2009}, so uniqueness of the coefficients gives $c_{\sigma,\bm\alpha}=c_{\sigma',\bm\alpha}$ \cite[\S~15]{deBoor1987BForm}. Denote the common value by $c_{\bm\alpha}$ and set it to zero if no cone contains the support. Since $\lambda_\rho$ vanishes on cones without the ray $\rho$, the local expansions \eqref{eq:cpp-local-ray-monomials} combine to give
\begin{align*}
 F(\bm z)=\sum_{|\bm\alpha|=k}c_{\bm\alpha}\prod_{\rho\in\operatorname{supp}\bm\alpha}
          \lambda_\rho(\bm z)^{\alpha_\rho},
 \qquad \bm z\in\R^d\times[0,\infty).\numberthis\label{eq:cpp-ray-monomials}
\end{align*}

Write the factors of one degree-$k$ monomial as $\lambda_1,\ldots,\lambda_k$, counting repetitions. The polarization identity \eqref{eq:cpp-max-polarization} gives
\begin{align*}
 \prod_{i=1}^k\lambda_i(\bm z)
 =\frac{1}{k!}\sum_{I\subseteq\{1,\ldots,k\}}(-1)^{k-|I|}
       \left(\sum_{i\in I}\lambda_i(\bm z)\right)^k .\numberthis\label{eq:cpp-polarized-hats}
\end{align*}

At $t=1$, \eqref{eq:cpp-homogeneous-lift} gives $F(\bm x,1)=f(\bm x)$. Thus \eqref{eq:cpp-ray-monomials}--\eqref{eq:cpp-polarized-hats} express $f$ as a linear combination of $h^k$, where each $h(\bm x)=\sum_{i\in I}\lambda_i(\bm x,1)$ is nonnegative and belongs to $\CPP_1(\R^d)$.

Let $\ell_1,\ldots,\ell_M$ be the affine pieces of $h$. Ovchinnikov's max--min representation applied to $-h$ gives $h=\min_{1\le r\le R}m_r$, where $m_r=\max_{i\in S_r}\ell_i$ for nonempty index sets $S_r$ \cite[Theorem~2.1]{Ovchinnikov2002}. Since $m_r\ge h\ge0$, the maximum over any nonempty set $J$ of indices is $H_J:=\max_{r\in J}m_r=\max\{0,\ell_i:i\in\bigcup_{r\in J}S_r\}$. Inclusion--exclusion gives
\begin{align*}
 h^k=\min_r m_r^k
 =\sum_{\varnothing\ne J\subseteq\{1,\ldots,R\}}(-1)^{|J|+1}\max_{r\in J}m_r^k
 =\sum_{\varnothing\ne J\subseteq\{1,\ldots,R\}}(-1)^{|J|+1}H_J^k.\numberthis\label{eq:cpp-min-power-expansion}
\end{align*}

\emph{3. Reduction to at most $d$ affine inputs.} Let $H=\max\{0,\ell_1,\ldots,\ell_M\}$. We prove by induction on $M$ that $H^q$ belongs to the span in \eqref{eq:cpp-affine-max} for every $1\le q\le k$. This holds by definition for $M\le d$. For $M>d$, the gradients $\nabla\ell_i$ satisfy a nontrivial linear relation. Relabel the inputs so that $v_M\ne0$ in this relation. Then for some constant $c$,
\begin{align*}
 \sum_{i=1}^M v_i\nabla\ell_i=\bm 0
 \quad\Longrightarrow\quad \sum_{i=1}^M v_i\ell_i=c
 \quad\Longrightarrow\quad
 \ell_M=\frac{c}{v_M}-\sum_{i=1}^{M-1}\frac{v_i}{v_M}\ell_i.
\end{align*}
Set $b=c/v_M$ and denote the nonzero coefficients $-v_i/v_M$ by $\alpha_1,\ldots,\alpha_p$ after relabeling the inputs. If $s=\sum_{i=1}^p\alpha_i>1$, choose $j$ with $\alpha_j>0$ and solve for $\ell_j$. The new relation and the sum of its input coefficients are
\begin{align*}
 \ell_j=\frac{\ell_M-b}{\alpha_j}
        -\sum_{\substack{1\le i\le p\\i\ne j}}\frac{\alpha_i}{\alpha_j}\ell_i,
 \qquad
 \frac{1}{\alpha_j}-\frac{s-\alpha_j}{\alpha_j}=1+\frac{1-s}{\alpha_j}<1.
\end{align*}
Label the input on the left as $\ell_M$ and order the coefficients on the right from largest to smallest. This gives \eqref{eq:cpp-ordered-relation}.

Lemma~\ref{lem:cpp-one-input-reduction} expresses $H^q$ as a linear combination of powers with $M-1$ affine inputs and exponents $1\le r_\nu\le q$. The induction hypothesis applies to each term. Taking $q=k$ for the maxima in \eqref{eq:cpp-min-power-expansion} gives
\begin{align*}
 h^k=\sum_\nu c_\nu H_\nu^{r_\nu}\quad(1\le r_\nu\le k),\qquad
 H_\nu=\max\{0,\ell_{\nu,1},\ldots,\ell_{\nu,N_\nu}\}\quad(N_\nu\le d).\numberthis\label{eq:cpp-final-generator-coefficients}
\end{align*}
Substituting \eqref{eq:cpp-final-generator-coefficients} into the polarized expansion \eqref{eq:cpp-polarized-hats} represents $f$ by the generators in \eqref{eq:cpp-affine-max}. Conversely, each generator is continuous and polynomial of degree at most $k$ on every polyhedral region where a given input attains the maximum.
\end{proof}

\subsection{Width bounds on a prescribed simplicial mesh}\label{app:mesh-width-proof}
\begin{proof}[Proposition~\ref{prop:mesh-widths}]
\emph{1. Decomposition of the vertex hats into maxima.}
We first express each nodal hat $\lambda_v$ as a linear combination of maxima of at most $d+1$ affine functions. On each simplex $T$ containing $v$, $\lambda_v$ agrees with the barycentric coordinate $b_{T,v}$ of $v$, viewed as an affine function on $\R^d$. On simplices not containing $v$, it vanishes. Its affine pieces therefore belong to $L_v=\{0\}\cup\{b_{T,v}:T\in\mathcal T,\ v\in T\}$. Since $\overline\Omega$ is convex, Ovchinnikov's max--min formula~\cite[Theorem~2.1]{Ovchinnikov2002} extends $\lambda_v$ to $\R^d$ using only these pieces. For each nonempty $S\subseteq L_v$, write $M_S=\max_{\ell\in S}\ell$. The representation of Koutschan et al.~\cite[\S~2]{KoutschanMoserPonomarchukSchicho2025} uses maxima over subsets of the original affine pieces and gives
\begin{align*}
 \lambda_v(\bm x)
 =\sum_{\substack{\varnothing\ne S\subseteq L_v\\ |S|\le d+1}}c_{v,S}M_S(\bm x),
 \qquad \bm x\in\overline\Omega.
 \numberthis\label{eq:mesh-hat-maxima}
\end{align*}
Since $|L_v|\le t_v+1$, at most $\binom{t_v+1}{m}$ terms in the expansion correspond to subsets $S$ of size $m$.

\emph{2. Construction and width of the shared first layer.}
To represent the maxima $M_S$ in \eqref{eq:mesh-hat-maxima}, we construct a shared first layer. For each vertex $v$ and each pair of distinct $\ell,\ell'\in L_v$, we require $\varrho_1(\ell-\ell')$ to lie in the span of its outputs. As \eqref{eq:mesh-oriented-affines} below shows, it suffices to impose this condition for one orientation of each pair. For each $v$, enumerate the elements of $L_v$ as $\ell_1,\ldots,\ell_{|L_v|}$, with $\ell_{|L_v|}=0$. Writing $\bm y^{(1)}=\varrho_1(\bm z^{(0)})\in\R^r$ for the vector of first-layer outputs in \eqref{eq:network}, we seek the following inclusion on $\overline\Omega$.
\begin{align*}
 \mathcal G_{\mathcal T}
 =\bigcup_{v\in\mathcal V}\{\varrho_1(\ell_i-\ell_j):1\le i<j\le |L_v|\}
 \subseteq\operatorname{span}\{y_1^{(1)},\ldots,y_r^{(1)}\}.
 \numberthis\label{eq:mesh-oriented-family}
\end{align*}

One orientation suffices because, on $\overline\Omega$, the span of $\mathcal G_{\mathcal T}$ contains all affine functions as well as $\varrho_1(\ell-\ell')$ for either ordering of $\ell,\ell'\in L_v$.
\begin{align*}
 \P_1(\R^d)|_{\overline\Omega}\subseteq\operatorname{span}\mathcal G_{\mathcal T},\qquad
 \bigcup_{v\in\mathcal V}\{\varrho_1(\ell-\ell'):\ell,\ell'\in L_v,\ \ell\ne\ell'\}
 \subseteq\operatorname{span}\mathcal G_{\mathcal T}.
 \numberthis\label{eq:mesh-oriented-affines}
\end{align*}
For the first inclusion in \eqref{eq:mesh-oriented-affines}, let $q_F$ be the barycentric coordinate opposite a boundary mesh facet $F$ in its adjacent simplex. By convexity, $q_F\ge0$ on $\overline\Omega$, so comparison with zero in \eqref{eq:mesh-oriented-family} gives $q_F=\varrho_1(q_F)\in\mathcal G_{\mathcal T}$. The inward unit normals $\bm n_F=\nabla q_F/\|\nabla q_F\|$ satisfy $\sum_F |F|\bm n_F=0$ by the divergence theorem, where $|F|$ is the $(d-1)$-dimensional measure of $F$. Thus $\sum_F |F|q_F/\|\nabla q_F\|$ is a positive constant, so $1$ belongs to the span of the $q_F$. Since $\Omega$ is bounded, its facet normals span $\R^d$. Hence the $q_F$ span $\P_1(\R^d)|_{\overline\Omega}$. The second inclusion in \eqref{eq:mesh-oriented-affines} follows from the first and the identity
\begin{align*}
 \varrho_1(\ell_j-\ell_i)=\varrho_1(\ell_i-\ell_j)-(\ell_i-\ell_j),
 \qquad 1\le i<j\le |L_v|.
 \numberthis\label{eq:mesh-shared-hinges}
\end{align*}

Now we count the width $r$ in \eqref{eq:mesh-oriented-family}. To represent the individual terms $\varrho_1(\ell_i)=\varrho_1(b_{T,v})$, take one unit $\varrho_1(\ell_H)$ for each distinct hyperplane $H$ supporting an interior mesh facet, where $\ell_H$ is a defining form for $H$. For each hyperplane supporting a boundary mesh facet, choose one such facet $F$ and take the unit $\varrho_1(q_F)$, which equals $q_F$ on $\overline\Omega$. This gives \(H_{\mathcal T}\) units in total. For each $b_{T,v}$, its zero set is the hyperplane $H$ supporting the facet of $T$ opposite $v$. Thus $b_{T,v}$ is proportional to the defining form already chosen for $H$. Since the boundary outputs span the affine functions by the proof of \eqref{eq:mesh-oriented-affines}, positive homogeneity and \eqref{eq:mesh-shared-hinges} give $\varrho_1(b_{T,v})$ as a linear combination of the chosen outputs.

Next consider differences $\ell_i-\ell_j$ between two nonzero pieces at $v$. For each unordered pair $\{T,T'\}$ of distinct elements containing $v$, take $\varrho_1(b_{T,v}-b_{T',v})$ as a candidate unit, choosing either orientation by \eqref{eq:mesh-shared-hinges}. This gives \(\sum_{v\in\mathcal V}\binom{t_v}{2}\) candidates. If $F=T\cap T'$ is an interior facet, then $b_{T,v}$ and $b_{T',v}$ agree on $F$ for each of its vertices $v$. Hence $b_{T,v}-b_{T',v}$ is a scalar multiple of $\ell_H$, where $H$ is the hyperplane containing $F$. By the same argument as for the individual pieces, its ReLU is a linear combination of the unit already counted for this facet and the boundary outputs. Omitting the $d$ candidates for each interior facet gives
\begin{align*}
 r\le H_{\mathcal T}+\sum_{v\in\mathcal V}\binom{t_v}{2}-dN_{d-1}^{\mathrm{int}}=m_0.
 \numberthis\label{eq:mesh-first-layer-count}
\end{align*}

\emph{3. Construction and width of the second layer.}
We use the shared first-layer output $\bm y^{(1)}$ to construct the second-layer output $\bm y^{(2)}=\varrho_1(\bm z^{(1)})\in\R^s$. For each vertex $v$, we require $M_S\in\operatorname{span}\{y_1^{(2)},\ldots,y_s^{(2)}\}$ for every $S$ in the expansion \eqref{eq:mesh-hat-maxima} of $\lambda_v$. Once this condition holds, the expansion gives
\begin{align*}
	\lambda_v\in\operatorname{span}\{y_1^{(2)},\ldots,y_s^{(2)}\},\qquad v\in\mathcal V.
 \numberthis\label{eq:mesh-hats-second-layer}
\end{align*}

Fix $v\in \mathcal V$ and $S=\{g_1,\ldots,g_m\}\subseteq L_v$ with $1\le m\le d+1$. For $m\ge3$, Zimmermann's construction~\cite[Theorem~2 and (104)--(106)]{Zimmermann2026} represents $M_S$ in the form
\begin{align*}
 M_S(\bm x)=\bm w_S^{\mathsf T}\varrho_1\!\left(\bm W_S\bm y_S^\dagger(\bm x)\right),
 \qquad \bm x\in\overline\Omega.
 \numberthis\label{eq:mesh-composed-layer}
\end{align*}
Here $n_m=\binom m2+m+1$, $\bm W_S\in\R^{b_m\times n_m}$ and $\bm w_S\in\R^{b_m}$. In the ordering of~\cite[(98)--(99)]{Zimmermann2026}, the feature vector is
\begin{align*}
 \bm y_S^\dagger=\Bigl(
  \varrho_1(g_1),\,\varrho_1(-g_1),\,
  \bigl(\varrho_1(g_i-g_1)\bigr)_{2\le i\le m},\,
  \bigl(\varrho_1(g_i-g_j)\bigr)_{1\le i<j\le m}
 \Bigr)^{\mathsf T}.
 \numberthis\label{eq:mesh-max-features}
\end{align*}
For $m=1$ and $m=2$, the maximum is $g_1$ and $g_1+\varrho_1(g_2-g_1)$, respectively, so in both cases it is a linear combination of the features in \eqref{eq:mesh-max-features}. Thus $\varrho_1(M_S)-\varrho_1(-M_S)=M_S$ gives \eqref{eq:mesh-composed-layer} with $b_1=b_2=2$.

Since $0\in L_v$, every nonzero coordinate in \eqref{eq:mesh-max-features} has the form $\varrho_1(\ell-\ell')$ for distinct $\ell,\ell'\in L_v$. By \eqref{eq:mesh-oriented-affines}, all coordinates of $\bm y_S^\dagger$ belong to $\operatorname{span}\mathcal G_{\mathcal T}$. Hence \eqref{eq:mesh-oriented-family} gives
\begin{align*}
 \bm y_S^\dagger(\bm x)=\bm A_S\bm y^{(1)}(\bm x),\qquad
 \bm A_S\in\R^{n_m\times r},\quad \bm x\in\overline\Omega.
 \numberthis\label{eq:mesh-feature-substitution}
\end{align*}
Substituting \eqref{eq:mesh-feature-substitution} into \eqref{eq:mesh-composed-layer} gives the block weight matrix $\bm W_S\bm A_S\in\R^{b_m\times r}$.

Now we count the width $s$ in \eqref{eq:mesh-hats-second-layer}. Place the blocks for all pairs $(v,S)$ in parallel. Each block with $|S|=m$ has $b_m$ units, so the count in Step~1 gives
\begin{align*}
 s\le\sum_{v\in\mathcal V}\sum_{m=1}^{d+1}b_m\binom{t_v+1}{m}
 =\sum_{v\in\mathcal V}B_d(t_v+1)=m_1.
 \numberthis\label{eq:mesh-second-layer-count}
\end{align*}

\emph{4. Construction and width of the third layer.}
The Bernstein expansion and polarization argument of Appendix~\ref{app:affine-max-decomposition} (see \eqref{eq:cpp-ray-monomials}--\eqref{eq:cpp-polarized-hats}) gives
\begin{align*}
 V_k(\mathcal T)
 =\operatorname{span}\Bigl\{h^k:h=\sum_{i=1}^p\lambda_{v_i},\
 1\le p\le k,\ T\in\mathcal T,\ v_1,\ldots,v_p\in\mathcal V\cap T\Bigr\},
 \numberthis\label{eq:mesh-hat-power-span}
\end{align*}
where the vertices $v_i$ may repeat. Choose a basis $h_1^k,\ldots,h_{m_2}^k$ from the powers in \eqref{eq:mesh-hat-power-span}, with $m_2=\dim V_k(\mathcal T)$. By \eqref{eq:mesh-hats-second-layer}, each $h_j$ is a linear combination $\bm a_j^{\mathsf T}\bm y^{(2)}$ of the second-layer outputs. Since $h_j\ge0$, one third-layer unit computes each basis function via
\begin{align*}
 y_j^{(3)}=\varrho_k\!\left(\bm a_j^{\mathsf T}\bm y^{(2)}\right)=h_j^k,
 \qquad 1\le j\le m_2.
 \numberthis\label{eq:mesh-third-layer-basis}
\end{align*}
Taking the coefficients of $f\in V_k(\mathcal T)$ in this fixed basis as the output weights proves \eqref{eq:mesh-cpp-representation}.

\emph{5. Estimates for the three hidden widths.}
Counting vertex--element incidences gives
\begin{align*}
 (d+1)N_d=\sum_{v\in\mathcal V}t_v\le\Delta N_0.
 \numberthis\label{eq:mesh-vertex-incidences}
\end{align*}
Since $\binom{t_v}{2}\le t_v(\Delta-1)/2$, substituting \eqref{eq:mesh-vertex-incidences} into \eqref{eq:mesh-width-local} gives \eqref{eq:mesh-width-incidence}. Here $H_{\mathcal T}\le(d+1)N_d$, since each simplex has $d+1$ facets.

For the first inequality in \eqref{eq:mesh-width-incidence-second}, we first show that $B_d(p+1)/p$ is nondecreasing on the positive integers. Expanding the sum and using $b_1=b_2=2$ gives
\begin{align*}
 \frac{B_d(p+1)}{p}
 =p+3+\frac{2}{p}
 +\sum_{m=3}^{d+1}b_m\frac{p+1}{m(m-1)}\binom{p-1}{m-2},
 \qquad p\ge1.
 \numberthis\label{eq:mesh-width-ratio}
\end{align*}
The first two terms of the defining sum contribute $p+3+2/p$, which equals $6$ at $p=1,2$ and increases thereafter. For $m\ge3$, both $p+1$ and $\binom{p-1}{m-2}$ in \eqref{eq:mesh-width-ratio} are nonnegative and nondecreasing in $p$. Thus $t_v\le\Delta$ gives $B_d(t_v+1)\le t_v B_d(\Delta+1)/\Delta$. Summing over $v$ and using \eqref{eq:mesh-vertex-incidences} gives the first bound.

For the second inequality in \eqref{eq:mesh-width-incidence-second}, set $j=m-i-1$ in \eqref{eq:mesh-max-width}. Since $(m-1-j)^j/j!\le\binom{m-2}{j}$, the binomial theorem gives
\begin{align*}
 \frac{b_m}{m!}
 &\le \frac{3^{m-2}}{2}\sum_{j=0}^{m-3}\frac{(m-1-j)^j}{j!}
 \le \frac{6^{m-2}}{2},\qquad m\ge3.
 \numberthis\label{eq:mesh-max-width-majorant}
\end{align*}
Using $b_1=b_2=2$, \eqref{eq:mesh-max-width-majorant}, and $\binom{\Delta+1}{m}\le 2\Delta^m/m!$, we obtain
\begin{align*}
 \frac{B_d(\Delta+1)}{\Delta}
 &\le 4+2\sum_{j=1}^{d}6^{j-1}\Delta^j
 \le \left(4+\frac{2(6^d-1)}{5}\right)\Delta^d
 \le (6\Delta)^d.
 \numberthis\label{eq:mesh-block-sum-bound}
\end{align*}
Multiplying \eqref{eq:mesh-block-sum-bound} by $(d+1)N_d$ gives the second bound.

For the third width, the restriction map $f\mapsto(f|_T)_{T\in\mathcal T}$ embeds $V_k(\mathcal T)$ into $\bigoplus_{T\in\mathcal T}(\P_k(\R^d)|_T)$. Each summand has dimension $M$, so $m_2=\dim V_k(\mathcal T)\le MN_d$, as claimed in \eqref{eq:mesh-width-local-third}.

\emph{6. Number of nonzero parameters.}
Write $\operatorname{nnz}(\bm A)$ for the number of nonzero entries of a matrix or vector $\bm A$. We count the entries in \eqref{eq:network} row by row. Steps~1--3 fix $\bm W^{(0)}$, $\bm b^{(0)}$, and $\bm W_1^{(1)}$ from $\mathcal T$ alone. For each $k$, the basis chosen in Step~4 fixes $\bm W_1^{(2)}$. Only the output row $\bm W_k^{(3)}$ depends on $f$. The biases $\bm b^{(1)},\bm b^{(2)},\bm b^{(3)}$ are zero.

The first layer has at most $m_0$ units, each with $d$ input weights and one bias. Hence
\begin{align*}
 \operatorname{nnz}(\bm W^{(0)})\le d m_0,\qquad
 \operatorname{nnz}(\bm b^{(0)})\le m_0.
 \numberthis\label{eq:mesh-first-parameter-count}
\end{align*}

The matrix $\bm W_1^{(1)}$ has one row block for each pair $(v,S)$ used in Step~3. Enumerate these pairs as $(v_1,S_1),\ldots,(v_q,S_q)$ in vertex order. Each block acts on the same vector $\bm y^{(1)}$, so \eqref{eq:mesh-composed-layer} and \eqref{eq:mesh-feature-substitution} give
\begin{align*}
 \bm W_1^{(1)}
 =\begin{bmatrix}
   \bm W_{S_1}\bm A_{S_1}\\ \vdots\\ \bm W_{S_q}\bm A_{S_q}
  \end{bmatrix}.
 \numberthis\label{eq:mesh-second-weight-matrix}
\end{align*}

For $S=\{g_1,\ldots,g_m\}$, the nonzero columns of $\bm A_S$ correspond to the first-layer outputs used to form $\bm y_S^\dagger$ in \eqref{eq:mesh-max-features}. Step~2 uses at most $1+\binom m2$ outputs for the chosen orientations of $g_1$ and the differences $g_i-g_j$ with $i<j$, and $d+1$ fixed boundary outputs $q_F$ to represent the affine corrections in \eqref{eq:mesh-shared-hinges}. Thus $\bm A_S$ can be chosen with at most $\binom m2+d+2$ nonzero columns. The same column bound holds for $\bm W_S\bm A_S$, since left multiplication by $\bm W_S$ preserves every zero column of $\bm A_S$. Counting at most $b_m$ nonzero entries in each of the remaining columns gives
\begin{align*}
 \operatorname{nnz}(\bm W_S\bm A_S)
 \le b_m\left(\binom m2+d+2\right).
 \numberthis\label{eq:mesh-block-parameter-count}
\end{align*}
Summing \eqref{eq:mesh-block-parameter-count} over the row blocks in \eqref{eq:mesh-second-weight-matrix} and using $|S_i|\le d+1$ and $\sum_{i=1}^q b_{|S_i|}=s\le m_1$ from Step~3 gives
\begin{align*}
 \operatorname{nnz}(\bm W_1^{(1)})
 =\sum_{i=1}^q\operatorname{nnz}(\bm W_{S_i}\bm A_{S_i})
 \le \left(\binom{d+2}{2}+1\right)m_1.
 \numberthis\label{eq:mesh-second-parameter-count}
\end{align*}

By the count in \eqref{eq:mesh-second-layer-count}, each vertex hat $\lambda_v$ is a linear combination of at most $B_d(t_v+1)\le B_d(\Delta+1)$ components of $\bm y^{(2)}$. Each $h_j=\bm a_j^{\mathsf T}\bm y^{(2)}$ uses at most $d+1$ distinct vertex hats, since their vertices belong to a single simplex by \eqref{eq:mesh-hat-power-span}. Thus the $j$th row $\bm a_j^{\mathsf T}$ of $\bm W_1^{(2)}$ has at most $(d+1)B_d(\Delta+1)$ nonzero entries. Summing over the $m_2$ rows gives
\begin{align*}
 \operatorname{nnz}(\bm W_1^{(2)})\le (d+1)B_d(\Delta+1)m_2.
 \numberthis\label{eq:mesh-third-parameter-count}
\end{align*}

The output row $\bm W_k^{(3)}$ contains the coefficients of $f$ in the $m_2$-element basis chosen in Step~4, so
\begin{align*}
 \operatorname{nnz}(\bm W_k^{(3)})\le m_2.
 \numberthis\label{eq:mesh-output-parameter-count}
\end{align*}
Adding \eqref{eq:mesh-first-parameter-count}, \eqref{eq:mesh-second-parameter-count}, \eqref{eq:mesh-third-parameter-count}, and \eqref{eq:mesh-output-parameter-count} gives
\begin{align*}
 P(N)\le (d+1)m_0
 +\left(\binom{d+2}{2}+1\right)m_1
 +\bigl((d+1)B_d(\Delta+1)+1\bigr)m_2.
 \numberthis\label{eq:mesh-parameter-count}
\end{align*}
Since $k\ge1$, the $N_0$ vertex hats are linearly independent in $V_k(\mathcal T)$, so \eqref{eq:mesh-vertex-incidences} gives $(d+1)N_d\le\Delta N_0\le\Delta\dim V_k(\mathcal T)$. By \eqref{eq:mesh-width-incidence}--\eqref{eq:mesh-width-incidence-second}, both $m_0$ and $m_1$ are $O_{d,\Delta}(N_d)$. With $m_2=\dim V_k(\mathcal T)$, \eqref{eq:mesh-parameter-count} therefore yields $P(N)=O_{d,\Delta}(\dim V_k(\mathcal T))$ uniformly in $k$. Finally, $\dim V_k(\mathcal T)\le MN_d$ by \eqref{eq:mesh-width-local-third}, where $M=\binom{d+k}{d}$, giving $P(N)=O_{d,k,\Delta}(N_d)$.
\end{proof}

\section{One-sided directional derivatives of positive-power networks}\label{app:positive-powers}
\subsection{The uniform quotient bound}\label{app:uniform-bound}
\begin{proof}[Proposition~\ref{prop:two-tangent-bound}]
Use the two-hidden-layer network in \eqref{eq:network}. Write $p_\nu=z^{(0)}_\nu$ and $B_\mu=z^{(1)}_\mu$ for its preactivations, and let $\bm a_\nu$ be row $\nu$ of $\bm W^{(0)}$. Fix $\bm x$. Applying \eqref{eq:activation-first-order} to the first layer and using $\varrho_1(v)=(v+|v|)/2$ gives
\begin{align*}
 \tau_{\bm x}B_\mu(\bm h)=\ell_\mu(\bm h)+e_\mu(\bm h),\qquad
 e_\mu(\bm h)=\frac12\sum_{\nu:p_\nu(\bm x)=0}
  (\bm W_1^{(1)})_{\mu\nu}|\bm a_\nu\cdot\bm h|.\numberthis\label{eq:two-layer-first-order-form}
\end{align*}
Here $\ell_\mu$ collects the terms linear in $\bm h$, and $e_\mu$ is even. Applying \eqref{eq:activation-first-order} to the second layer gives
\begin{align}\label{eq:two-layer-tangent-form}
 \tau_{\bm x}N
 =\sum_{\mu:B_\mu(\bm x)\ne0}\sum_{r=1}^k
   (\bm W_r^{(2)})_\mu\varrho_r'(B_\mu(\bm x))(\ell_\mu+e_\mu)
 +\sum_{\mu:B_\mu(\bm x)=0}(\bm W_1^{(2)})_\mu\varrho_1(\ell_\mu+e_\mu).
\end{align}
The first sum belongs to $\mathcal E_d+\mathcal L_d$. For scalars $\ell,e$,
\begin{align*}
 \left|\varrho_1(\ell+e)-\varrho_1(\ell)-\frac e2\right|
 =\frac{\bigl||\ell+e|-|\ell|\bigr|}{2}
 \le \frac{|e|}{2}.\numberthis\label{eq:relu-quotient-remainder}
\end{align*}
In the second sum of \eqref{eq:two-layer-tangent-form}, replace $\varrho_1(\ell_\mu+e_\mu)$ by $\varrho_1(\ell_\mu)+e_\mu/2$. The resulting function $u_{\bm x}$ belongs to $\mathcal E_d+\mathcal L_d$. By \eqref{eq:relu-quotient-remainder} and \eqref{eq:two-layer-first-order-form},
\begin{align*}
 \begin{aligned}
 |\tau_{\bm x}N(\bm h)-u_{\bm x}(\bm h)|
 &\le\frac14\sum_{\mu:B_\mu(\bm x)=0}|(\bm W_1^{(2)})_\mu|
     \sum_{\nu:p_\nu(\bm x)=0}|(\bm W_1^{(1)})_{\mu\nu}|\,|\bm a_\nu\cdot\bm h|\\
 &\le C_N\|\bm h\|,\qquad
 C_N=\frac14\sum_{\mu,\nu}|(\bm W_1^{(2)})_\mu|\,|(\bm W_1^{(1)})_{\mu\nu}|\,\|\bm a_\nu\|.
 \end{aligned}\numberthis\label{eq:quotient-network-remainder}
\end{align*}
Taking the quotient norm and then the supremum over $\bm x$ gives $\mathfrak M(N)\le C_N$. By Cauchy--Schwarz,
\begin{align*}
 4C_N
 &\le\|\bm W_1^{(1)}\|_F
       \left(\sum_{\mu,\nu}|(\bm W_1^{(2)})_\mu|^2\|\bm a_\nu\|^2\right)^{1/2}
 =\|\bm W_1^{(1)}\|_F\,\|\bm W_1^{(2)}\|_2\,\|\bm W^{(0)}\|_F,
\end{align*}
which proves \eqref{eq:tangent-parameter-bound}.
\end{proof}

\subsection{Facewise rigidity of one-sided directional derivatives}
\label{app:face-rigidity}

\begin{proof}[Theorem~\ref{prop:local-cpp-rigidity}]
\emph{Step 1. Reduce to the endpoints of a segment.} The given component of $\relint S\cap U$ is open in $\operatorname{aff}S$ and hence polygonally connected. It suffices to prove \eqref{eq:face-rigidity} for the endpoints of a segment $\bm x(t)=(1-t)\bm x_0+t\bm x_1$, $0\le t\le1$, in the component.

Write $u_t=\tau_{\bm x(t)}f$. The tangent cone $C_P$ of each incident full-dimensional polyhedron $P$ is fixed along $\relint S$, since the same inequalities are active there. If $p_P$ is the polynomial piece on $P$, then
\begin{align*}
 u_t(\bm h)=\nabla p_P(\bm x(t))\cdot\bm h,\qquad \bm h\in C_P.
 \numberthis\label{eq:face-polynomial-family}
\end{align*}
Thus $u_t$ is continuous and linear on each cone, and $u_t(\bm h)$ is polynomial in $t$ on the entire segment for each fixed $\bm h$.

Choose a finite central hyperplane arrangement $\mathcal H$ refining the fan of tangent cones and containing $\bm a_\nu^\perp$ for every nonzero row $\bm a_\nu$ of $\bm W^{(0)}$. The chambers of $\mathcal H$ are the open regions cut out by the hyperplanes. Fix a normal $\bm n_H\ne0$ for each $H\in\mathcal H$. To obtain \eqref{eq:face-rigidity}, we will show that
\begin{gather*}
 u_1-u_0\in\mathcal V_{\mathcal H}
 :=\mathcal L_d+\operatorname{span}\{\bm h\mapsto|\bm n_H\cdot\bm h|:H\in\mathcal H\}.\numberthis\label{eq:face-even-linear-space}
\end{gather*}

\emph{Step 2. Write the network formula on an interval of fixed signs.} We seek a formula for $u_t$ analogous to \eqref{eq:two-layer-tangent-form}. For this purpose, we work on a subinterval $J$ on which the network preactivations have fixed signs. As in Appendix~\ref{app:uniform-bound}, denote the first- and second-layer preactivations by $p_\nu$ and $B_\mu$, respectively. Each $p_\nu(\bm x(t))$ is affine in $t$. Choose an open subinterval of $(0,1)$ avoiding the zeros of the first-layer preactivations that do not vanish identically. Each $\varrho_r(p_\nu(\bm x(t)))$ then equals either zero or $p_\nu(\bm x(t))^r$, so each $B_\mu(\bm x(t))$ is polynomial on the subinterval. Choose a smaller nonempty open interval $J$ avoiding the finitely many roots of the nonzero second-layer polynomials. On $J$ every preactivation vanishes identically or has fixed nonzero sign.

Let $Z_1$ and $Z_2$ index the first- and second-layer preactivations, respectively, that vanish on $J$. By \eqref{eq:two-layer-first-order-form}, the directional derivative of each $B_\mu$ has the form
\begin{align*}
 Q_\mu(t,\bm h):=\tau_{\bm x(t)}B_\mu(\bm h)
 &=\bm\gamma_\mu(t)\cdot\bm h+e_\mu(\bm h),\qquad
 e_\mu(\bm h)=\frac12\sum_{\nu\in Z_1}(\bm W_1^{(1)})_{\mu\nu}
                 |\bm a_\nu\cdot\bm h|.
 \numberthis\label{eq:local-preactivation-tangent-form}
\end{align*}
The fixed signs on $J$ make $\bm\gamma_\mu$ a vector polynomial in $t$, and the fixed index set $Z_1$ makes $e_\mu$ independent of $t$. Since $\mathcal H$ contains $\bm a_\nu^\perp$ for every nonzero $\bm a_\nu$, $e_\mu$ belongs to $\mathcal V_{\mathcal H}$ and is linear on each chamber $C$ of $\mathcal H$. Thus $Q_\mu(t,\cdot)\in\mathcal V_{\mathcal H}$ for each $t\in J$, and on $C$ we have
\begin{align*}
 Q_\mu(t,\bm h)=\bm p_{\mu C}(t)\cdot\bm h\quad(\bm h\in C,\ t\in J),\qquad
 \bm p_{\mu C}(t)=\bm\gamma_\mu(t)+\nabla(e_\mu|_C).
 \numberthis\label{eq:chamber-switching-normals}
\end{align*}
Write $w_\mu=(\bm W_1^{(2)})_\mu$, and let $M$ be the set of indices $\mu\in Z_2$ for which $\bm\gamma_\mu$ is nonconstant on $J$. Since $f=N$ on $U$, \eqref{eq:two-layer-tangent-form} gives
\begin{align*}
 u_t(\bm h)&=\sum_{\mu\notin Z_2}\sum_{r=1}^k
 (\bm W_r^{(2)})_\mu\varrho_r'(B_\mu(\bm x(t)))Q_\mu(t,\bm h)
 +\sum_{\mu\in Z_2}w_\mu\varrho_1(Q_\mu(t,\bm h))\\
 &=A_t(\bm h)+C(\bm h)+\sum_{\mu\in M}w_\mu\mathbf1_{\{Q_\mu(t,\bm h)>0\}}
   \bigl(\bm\gamma_\mu(t)\cdot\bm h+e_\mu(\bm h)\bigr),\qquad t\in J.
 \numberthis\label{eq:local-tangent-form}
\end{align*}
Here $A_t(\bm h)$ denotes the sum over $\mu\notin Z_2$, and $C(\bm h)$ collects the terms in $Z_2\setminus M$. By \eqref{eq:local-preactivation-tangent-form}, $C(\bm h)$ is independent of $t$. For each $\mu\notin Z_2$, $B_\mu(\bm x(t))$ is a polynomial of fixed nonzero sign on $J$, so $\varrho_r'(B_\mu(\bm x(t)))$ is polynomial in $t$. Consequently $A_t$ is a polynomial in $t$ with coefficients in $\mathcal V_{\mathcal H}$.

To compare the signs in \eqref{eq:local-tangent-form} as $t$ varies, we shrink $J$ once more. Consider the family $\mathcal S=\{\bm p_{\mu C}:\mu\in M,\ C\text{ a chamber of }\mathcal H\} \cup\{\bm n_H\}_{H\in\mathcal H}$. We choose $J$ so that, for every $\bm a,\bm b\in\mathcal S$ and all $s,t\in J$,
\begin{equation}\label{eq:face-persistent-parallelism}
 \bm a(t)\ne\bm 0,\qquad
 \bm a(t)\parallel\bm b(t)\quad\Longleftrightarrow\quad
 \bm a(s)\parallel\bm b(s).
\end{equation}
Thus any two normals are either parallel throughout $J$ or nonparallel throughout $J$. This can be done since each $\bm p_{\mu C}$ in $\mathcal S$ is a nonconstant vector polynomial by \eqref{eq:chamber-switching-normals}. Each normal in $\mathcal S$ therefore vanishes at only finitely many points. For each pair $\bm a,\bm b\in\mathcal S$, each coordinate expression $a_i b_j-a_j b_i$, $i<j$, is a polynomial and has only finitely many roots unless it vanishes identically. Choose a nonempty open subinterval avoiding all the exceptional points.

Fix $t_0\in J$ and let $\mathcal H_{t_0}=\mathcal H\cup \{\bm p_{\mu C}(t_0)^\perp\}_{\mu\in M,\,C}$. With $t_0$ fixed, let $\bm h$ vary in a chamber $D$ of $\mathcal H_{t_0}$. For each $\mu\in M$, $Q_\mu(t_0,\bm h)$ has fixed nonzero sign on $D$. Now fix $\bm h_0\in D$ and vary $t$ near $t_0$. By continuity in $t$, $Q_\mu(t,\bm h_0)$ has the same sign as $Q_\mu(t_0,\bm h_0)$ for all $t$ sufficiently close to $t_0$. Subtracting \eqref{eq:local-tangent-form} at $t_0$ from the same formula at $t$ cancels $C(\bm h_0)$ and gives
\begin{align}\label{eq:face-local-difference}
 (u_t-A_t)(\bm h_0)-(u_{t_0}-A_{t_0})(\bm h_0)
 =\sum_{\mu\in M}w_\mu\mathbf1_{\{Q_\mu(t_0,\bm h_0)>0\}}\,
       (\bm\gamma_\mu(t)-\bm\gamma_\mu(t_0))\cdot\bm h_0 .
\end{align}
For fixed $\bm h_0$, $u_t(\bm h_0)$ is polynomial on $[0,1]$ by \eqref{eq:face-polynomial-family}. Extend $A_t$ and $\bm\gamma_\mu(t)$ from $J$ by their polynomial formulas. Since the indicators in \eqref{eq:face-local-difference} are evaluated at $t_0$, both sides are polynomials in $t$ that agree near $t_0$ and hence on $[0,1]$. Subtracting the identity at $t=0$ from the identity at $t=1$ gives
\begin{align}\label{eq:face-endpoint-difference}
 (u_1-A_1)(\bm h_0)-(u_0-A_0)(\bm h_0)
 =\sum_{\mu\in M}w_\mu\mathbf1_{\{Q_\mu(t_0,\bm h_0)>0\}}\,
       (\bm\gamma_\mu(1)-\bm\gamma_\mu(0))\cdot\bm h_0 .
\end{align}
Since $A_t$ is a polynomial in $t$ with coefficients in $\mathcal V_{\mathcal H}$, we have $A_1-A_0\in\mathcal V_{\mathcal H}$. It suffices to show that $W=(u_1-A_1)-(u_0-A_0)\in\mathcal V_{\mathcal H}$.

\emph{Step 3. Group the endpoint terms by hyperplane.} Each summand in \eqref{eq:face-endpoint-difference} is linear on each chamber $D$ of $\mathcal H_{t_0}$, but the linear form determining the sign of $Q_\mu(t_0,\cdot)$ can vary with $D$. To obtain a global ReLU representation of $W$, we group the summands by hyperplane.

For each $\mu\in M$, let $H_\mu$ be the hyperplane orthogonal to the leading coefficient of the nonconstant vector polynomial $\bm\gamma_\mu$. By \eqref{eq:chamber-switching-normals}, $\bm p_{\mu C}$ has the same leading coefficient as $\bm\gamma_\mu$ for every chamber $C$ of $\mathcal H$. As $H$ ranges over the distinct hyperplanes $H_\mu$, the sets $\mathcal M_H=\{\mu\in M:H_\mu=H\}$ partition $M$. For each chamber $D$ of $\mathcal H_{t_0}$, grouping the terms in \eqref{eq:face-endpoint-difference} gives
\begin{equation}\label{eq:face-segment-difference}
  W(\bm h)=\sum_H \sum_{\mu\in\mathcal M_H}w_\mu\mathbf1_{\{Q_\mu(t_0,\bm h)>0\}}
  \bigl(\bm\gamma_\mu(1)-\bm\gamma_\mu(0)\bigr)\cdot\bm h=\sum_H W_H(\bm h),\qquad \bm h\in D.
\end{equation}

For adjacent chambers $D_+$ and $D_-$ of $\mathcal H_{t_0}$, let $F$ be the common facet of their closures and set $K=\operatorname{span}F$. We show that all indices $\mu\in M$ for which $Q_\mu(t_0,\cdot)$ changes sign across $F$ belong to the same group in \eqref{eq:face-segment-difference}. More precisely, write $\operatorname{sgn}Q_\mu|_D$ for the constant sign of $Q_\mu(t_0,\cdot)$ on a chamber $D$ of $\mathcal H_{t_0}$. We claim that for any $\mu,\nu\in M$,
\begin{equation}\label{eq:face-switching-groups}
 \left.
 \begin{aligned}
  \operatorname{sgn}Q_\mu|_{D_+}&\ne\operatorname{sgn}Q_\mu|_{D_-}\\
  \operatorname{sgn}Q_\nu|_{D_+}&\ne\operatorname{sgn}Q_\nu|_{D_-}
 \end{aligned}
 \right\}
 \quad\Longrightarrow\quad H_\mu=H_\nu .
\end{equation}

If both signs change across $F$, continuity gives $Q_\mu(t_0,\cdot)=Q_\nu(t_0,\cdot)=0$ on $F$. Let $C$ be the chamber of $\mathcal H$ containing $D_+$. By \eqref{eq:chamber-switching-normals}, the normals $\bm p_{\mu C}(t_0)$ and $\bm p_{\nu C}(t_0)$ are both perpendicular to $K$. They are therefore parallel at $t_0$ and remain parallel throughout $J$ by Step~2. Their leading coefficients are parallel, giving $H_\mu=H_\nu$.

\emph{Step 4. Extend each group across the chambers.} We show that $W_H$ extends to an element of $\mathcal V_H:=\mathcal L_d+\operatorname{span}\{\bm h\mapsto|\bm n_H\cdot\bm h|\}$ for $H\in\mathcal H$, and to a linear form for $H\notin\mathcal H$.

By \eqref{eq:face-polynomial-family} and the properties of $A_t$ in Step~2, $W$ is continuous and linear on each chamber of $\mathcal H$. Write $W^\pm$ for the linear forms of $W$ on $D_\pm$, and likewise $W_H^\pm$ for $W_H$. If an index in $\mathcal M_H$ switches across $F$, then by \eqref{eq:face-switching-groups} $W_{H'}^+\equiv W_{H'}^-$ for all $H'\neq H$. Subtracting the two chamber formulas in \eqref{eq:face-segment-difference} gives
\begin{equation}\label{eq:face-group-jump}
 W^+-W^-\equiv W_H^+-W_H^-.
\end{equation}
\begin{itemize}
\item $W_H^+\not\equiv W_H^-$ only happens when $K\in\mathcal H$. If $K\notin\mathcal H$, then $D_+$ and $D_-$ lie in the same chamber, so $W^+\equiv W^-$. Then \eqref{eq:face-group-jump} implies $W_H^+\equiv W_H^-$ for all $H$.

\item More precisely, $W_H^+\not\equiv W_H^-$ only happens when $H=K\in\mathcal H$. By \eqref{eq:face-segment-difference}, $Q_\mu(t_0,\cdot)$ changes sign across $F$ for some $\mu\in\mathcal M_H$. As in Step~3, $\bm p_{\mu C}(t_0)\perp K$, so $\bm p_{\mu C}(t_0)\parallel\bm n_K$. By \eqref{eq:face-persistent-parallelism}, $\bm p_{\mu C}(t)\parallel\bm n_K$ for every $t\in J$. The leading coefficient of $\bm p_{\mu C}$ is therefore normal to $K$. By \eqref{eq:chamber-switching-normals}, $\bm\gamma_\mu$ has the same leading coefficient, so $H=H_\mu=K$.

\item If $W_H^+\not\equiv W_H^-$, the two linear forms still agree on $F$. Since $W$ is continuous, $W^+=W^-$ on $F$. Hence \eqref{eq:face-group-jump} gives $W_H^+=W_H^-$ on $F$.
\end{itemize}

For $H\notin\mathcal H$, chamber adjacency gives a single linear formula for $W_H$ on all chambers. For $H\in\mathcal H$, the same argument gives one linear form $\ell_\pm$ on the chambers in each half-space $\{\pm\bm n_H\cdot\bm h>0\}$. The two forms agree on a facet spanning $H$, so $\ell_+(\bm h)-\ell_-(\bm h)=2c_H\,\bm n_H\cdot\bm h$ for some $c_H\in\R$. Hence $W_H$ extends to the function
\begin{gather*}
 \bm h\longmapsto \frac{\ell_+(\bm h)+\ell_-(\bm h)}{2}
                   +c_H|\bm n_H\cdot\bm h|
 \quad\text{in }\mathcal V_H .
\end{gather*}
The extensions sum to $W$ on the chambers of $\mathcal H_{t_0}$ and hence everywhere by continuity. Thus $W\in\mathcal V_{\mathcal H}$, as required.
\end{proof}

\section{A two-layer construction on global polyhedral cells}\label{app:global-cells}
\subsection{Factorization on polyhedral cells}\label{app:cell-factorization}
\begin{proof}[Proposition~\ref{prop:step-upper}]
By \eqref{eq:pp-cell-decomposition} and the triangulation theorem of Hinrichsen and Krause \cite[Remark~4.4]{HinrichsenKrause1983}, it suffices to realize $p\mathbf1_Q$, where $p\in\P_k(\R^d)$ and $Q$ is the relative interior of an $r$-dimensional generalized simplex. Let $\bm v_1,\ldots,\bm v_m$ be the vertices of $\overline Q$, with $m\ge1$, and $\bm w_1,\ldots,\bm w_n$ its ray generators \cite[\S~17]{Rockafellar1970}. On $H=\operatorname{aff}Q$, the affine coordinates $\theta_i,\xi_j$ are determined by $\bm x=\sum_i\theta_i\bm v_i+\sum_j\xi_j\bm w_j$ and $\sum_i\theta_i=1$. Extending these coordinates affinely to $\R^d$, we can write
\begin{align*}
 Q=\left\{\bm x\in\R^d\;\middle|\;
   \begin{array}{ll}
    \theta_i(\bm x)>0 & (1\le i\le m),\\
    \xi_j(\bm x)>0    & (1\le j\le n),\\
    y_\ell(\bm x)=0   & (r<\ell\le d)
   \end{array}\right\},
 \qquad m+n=r+1\quad(r=\dim Q).\numberthis\label{eq:step-section-coordinates}
\end{align*}
The last $d-r$ affine equations define $H$.

By \eqref{eq:step-section-coordinates}, on $\R^d$ we have
\begin{align*}
 \mathbf1_Q=
 \left(\prod_{j=1}^m\mathbf1_{\{\theta_j>0\}}\right)
 \left(\prod_{j=1}^n\mathbf1_{\{\xi_j>0\}}\right)
 \left(\prod_{\ell=r+1}^d\mathbf1_{\{y_\ell=0\}}\right).\numberthis\label{eq:step-cell-indicator}
\end{align*}
In the first product, write $a_j=\mathbf1_{\{\theta_j>0\}}$. On $H$, $\sum_j\theta_j=1$ implies $\prod_j(a_j-1)=0$. So
\begin{gather*}
 \prod_j a_j=\prod_j a_j-\prod_j(a_j-1)=\sum_{i=1}^m\prod_{j<i}(a_j-1)\prod_{j>i}a_j.\numberthis\label{eq:step-indicator-telescoping}
\end{gather*}
Since the last product in \eqref{eq:step-cell-indicator} equals $\mathbf1_H$, using $a_j-1=-\mathbf1_{\{\theta_j\le0\}}$ gives
\begin{align*}
 \mathbf1_Q=
 \sum_{i=1}^m(-1)^{i-1}
     \prod_{j<i}\mathbf1_{\{\theta_j\le0\}}
     \prod_{j>i}\mathbf1_{\{\theta_j>0\}}
     \prod_{j=1}^n\mathbf1_{\{\xi_j>0\}}
     \prod_{\ell=r+1}^d\mathbf1_{\{y_\ell=0\}}.\numberthis\label{eq:step-simplex-identity}
\end{align*}
The product in \eqref{eq:step-cell-indicator} has $d+1$ factors. The $i$th summand in \eqref{eq:step-simplex-identity} omits the test on $\theta_i$, leaving $d$ factors in all. The first $r$ items in the $i$th summand test the signs of the coordinates
\begin{gather*}
(y_1,\ldots,y_r)
=(\theta_1,\ldots,\widehat{\theta_i},\ldots,\theta_m,\xi_1,\ldots,\xi_n).\numberthis\label{eq:step-cell-monomial-coordinates}
\end{gather*}
Since $\theta_i=1-\sum_{j\ne i}\theta_j$, these are affine coordinates on $H$. For each $i$, expand $p|_H$ in these coordinates. In each monomial $y_1^{s_1}\cdots y_r^{s_r}$, pair each power $y_\ell^{s_\ell}$ with the corresponding sign test in the $i$th summand of \eqref{eq:step-simplex-identity}. Thus $p\mathbf1_Q$ is a linear combination of products of the form
\begin{align*}
 \prod_{\ell=1}^{i-1}\bigl(y_\ell^{s_\ell}\mathbf1_{\{y_\ell\le0\}}\bigr)
 \prod_{\ell=i}^{r}\bigl(y_\ell^{s_\ell}\mathbf1_{\{y_\ell>0\}}\bigr)
 \prod_{\ell=r+1}^{d}\mathbf1_{\{y_\ell=0\}}.\numberthis\label{eq:step-product-decomposition}
\end{align*}
Here the $s_\ell$ are nonnegative integers with $\sum_{\ell=1}^r s_\ell\le k$. For $s\ge 1$, we have
\begin{align*}
 u^s\mathbf1_{\{u\le0\}}=(-1)^s\varrho_s(-u),\quad
 u^s\mathbf1_{\{u>0\}}=\varrho_s(u),\quad \mathbf1_{\{u=0\}}=1-\varrho_0(u)-\varrho_0(-u).\numberthis\label{eq:step-signed-power-factors}
\end{align*}
Thus each factor in \eqref{eq:step-product-decomposition} belongs to $\fnn^0_{1,k}(\R^d)$. By the polarization identity~\eqref{eq:cpp-max-polarization}, the product of these $d$ factors is a linear combination of $d$th powers of their subset sums. A final $\varrho_d$ layer therefore realizes the product, by \eqref{eq:signed-power-identity}. Combining these products gives
\begin{gather*}
p\mathbf1_Q\in\mathrm{MLP}(\{\varrho_0,\ldots,\varrho_k\}\to\varrho_d;\R^d)
\subseteq \fnn^0_{2,k}(\R^d),
\end{gather*}
where the inclusion follows from $d\le k$.
\end{proof}

\subsection{Two-layer representation with final power \texorpdfstring{$k+d-1$}{k+d-1}}\label{app:higher-final-power}
\begin{proof}[Proposition~\ref{prop:pp-higher-final-power}]
	Take a product in \eqref{eq:step-product-decomposition} from Appendix~\ref{app:cell-factorization}. We show that this product is a polynomial of degree at most $k+d-1$ in functions of the form $\varrho_0\circ\ell$ or $\varrho_1\circ\ell$, where $\ell$ ranges over affine functions on $\R^d$. For $s\ge1$, the first two identities in \eqref{eq:step-signed-power-factors} take the form
	\begin{align*}
		u^s\mathbf1_{\{u\le0\}} = \bigl(-\varrho_1(-u)\bigr)^s,
		\qquad u^s\mathbf1_{\{u>0\}} = \varrho_1(u)^s.
		\numberthis\label{eq:cell-factors-first-power}
	\end{align*}
	
	Let $a$ be the number of positive exponents among $s_1,\ldots,s_r$. By \eqref{eq:cell-factors-first-power}, these $a$ factors contribute total degree $\sum_{\ell=1}^r s_\ell$ in the first-layer ReLU outputs. The remaining $r-a$ sign indicators and $d-r$ equality indicators are affine functions of the first-layer $\varrho_0$ outputs. Thus the degree of the product in the first-layer outputs is at most
	\begin{align*}
		\sum_{\ell=1}^r s_\ell+(r-a)+(d-r)=\sum_{\ell=1}^r s_\ell+d-a.
		\numberthis\label{eq:cell-product-degree-bound}
	\end{align*}
	If $a\ge1$, the bound in \eqref{eq:cell-product-degree-bound} is at most $k+d-1$ since $\sum_{\ell=1}^r s_\ell\le k$. If $a=0$, then all exponents $s_\ell$ are zero, so \eqref{eq:cell-product-degree-bound} reduces to $d\le k+d-1$. Lemma~\ref{lem:polynomial-evaluation} therefore realizes each product with a single $\varrho_{k+d-1}$ layer. Summing gives \eqref{eq:pp-higher-final-power}.
\end{proof}

\section{Networks with a fixed final power}\label{app:fixed-final-depth}
\subsection{The global space \texorpdfstring{$\mathcal S_{d,k}$}{S(d,k)}}\label{app:global-output-space}
\begin{lemma}[A span characterization of $\mathcal S_{d,k}$]\label{lem:fixed-final-span}
For $d,k\ge2$,
\begin{gather*}
 \operatorname{span}\{\varrho_k\circ z:z\in\mathcal S_d\}
 =\mathcal S_{d,k}\subsetneq\PP_k(\R^d).\numberthis\label{eq:fixed-final-span}
\end{gather*}
\end{lemma}
\begin{proof}
First, $\mathcal S_{d,k}\subsetneq\PP_k(\R^d)$. Indeed, the function $x_1^k\varrho_0(x_2)$ in Figure~\ref{fig:fixed-final-depth} has a jump of size $t^k$ at $t\bm e_1$ for $t>0$. For a function in $\mathcal S_{d,k}$, the continuous summand contributes no jump, and the growth bound on the remainder limits the jump to $O((1+t)^{k-1})$.

Given $z\in\mathcal S_d$, we prove $\varrho_k(z)\in \mathcal S_{d,k}$. Write $z=g+b$ as in \eqref{eq:stable-affine-space}, with $b$ bounded. Since $g$ has finitely many affine pieces, $|g(\bm x)| = O(1+\|\bm x\|_\infty)$ for all $\bm x\in\R^d$. So
\begin{gather*}
 |\varrho_k(z)-\varrho_k(g)|=|(\varrho_1(g+b))^k-(\varrho_1(g))^k|\le k|b|(|g|+|b|)^{k-1}
 =O\bigl((1+\|\bm x\|_\infty)^{k-1}\bigr).\numberthis\label{eq:fixed-final-growth-remainder}
\end{gather*}
Note that $\varrho_k(z)=\varrho_k(g)+(\varrho_k(z)-\varrho_k(g))$, with $\varrho_k(g)\in\CPP_k(\R^d)$. The remainder $\varrho_k(z)-\varrho_k(g)$ belongs to $\PP_k(\R^d)$ and satisfies the growth bound in \eqref{eq:fixed-final-growth-remainder}. Thus $\varrho_k(z)\in \mathcal S_{d,k}$ by \eqref{eq:stable-higher-degree-space}.

Conversely, we first show that $\CPP_k(\R^d)\subseteq\operatorname{span}\{\varrho_k\circ z:z\in\mathcal S_d\}$. Since $\mathcal S_d$ is a vector space containing the constants, applying Lemma~\ref{lem:polynomial-evaluation} to the polynomial $t_1\cdots t_s$ and substituting $t_i=z_i(\bm x)$ gives
\begin{gather*}
	z_1\cdots z_s\in\operatorname{span}\{\varrho_k\circ z:z\in\mathcal S_d\},
	\qquad z_1,\ldots,z_s\in\mathcal S_d,\quad 1\le s\le k.\numberthis\label{eq:fixed-final-products}
\end{gather*}
Now take $z_1=\cdots=z_s=h$, where $h=\max\{0,\ell_1,\ldots,\ell_N\}$ for affine functions $\ell_j$. Since $h\in\CPP_1(\R^d)\subseteq\mathcal S_d$, \eqref{eq:fixed-final-products} gives $h^s\in\operatorname{span}\{\varrho_k\circ z:z\in\mathcal S_d\}$ for every $1\le s\le k$. By \eqref{eq:cpp-affine-max}, these powers span $\CPP_k(\R^d)$, proving the inclusion. It remains to show that every $r\in\PP_k(\R^d)$ satisfying the growth bound in \eqref{eq:stable-higher-degree-space} also belongs to the span.

Refine the partition of $r$ into relative interiors of generalized simplices as in Appendix~\ref{app:cell-factorization}. By \eqref{eq:pp-cell-decomposition}, it suffices to show that $p\mathbf1_Q$ belongs to the span for a single such cell $Q$, where $p\in\P_k(\R^d)$ agrees with $r$ on $Q$. Write $p|_Q$ in the independent affine coordinates $\bm\theta=(\theta_1,\ldots,\theta_{m-1})$ and $\bm\xi=(\xi_1,\ldots,\xi_n)$ of \eqref{eq:step-section-coordinates}. If $n\ge1$, let $H(\bm\xi)$ be the sum of the degree-$k$ terms involving only $\bm\xi$. Fix $\bm\theta$ at its value at a point of $Q$. For every $\bm v\in(0,\infty)^n$, the point $\bm x(t)$ with coordinates $(\bm\theta,t\bm v)$ stays in $Q$ for $t>0$. It depends affinely on $t$, so $\|\bm x(t)\|_\infty=O(t)$. Since all other terms have degree at most $k-1$ in $\bm\xi$, the growth bound in \eqref{eq:stable-higher-degree-space} gives
\begin{align*}
 H(\bm v)=\lim_{t\to\infty}\frac{p(\bm x(t))}{t^k}=\lim_{t\to\infty}\frac{r(\bm x(t))}{t^k}=0.\numberthis\label{eq:fixed-final-cell-ray}
\end{align*}
Thus $H$ vanishes on an open set and is identically zero. Every degree-$k$ monomial therefore contains a factor $\theta_i$. For $n=0$ this is immediate, since there are no $\xi_j$.

Extend the coordinates affinely to $\R^d$, so they belong to $\CPP_1(\R^d)\subseteq\mathcal S_d$. Both $\mathbf1_Q$ and $\theta_i\mathbf1_Q$ also belong to $\mathcal S_d$ by \eqref{eq:stable-affine-space}, since they are piecewise affine and $0<\theta_i\le1$ on $Q$. For a monomial $M$ of degree at most $k-1$, $M\mathbf1_Q$ has at most $k$ factors. For a degree-$k$ monomial $M=\theta_i M'$, the identity $M\mathbf1_Q=(\theta_i\mathbf1_Q)M'$ gives exactly $k$ factors. By \eqref{eq:fixed-final-products}, each $M\mathbf1_Q$ belongs to the span, and so does their linear combination $p\mathbf1_Q$.
\end{proof}

\subsection{Output spaces and stabilization depths}\label{app:output-stabilization}
\begin{proof}[Theorem~\ref{thm:fixed-final-depth}]
We prove \eqref{eq:fixed-final-cpp}--\eqref{eq:fixed-final-global} in turn.
\leavevmode\par\nopagebreak
\paragraph*{Proof of \eqref{eq:fixed-final-cpp} for $\CPP_k(D)$.}
By \eqref{eq:cpp-three-mlp} and Lemma~\ref{lem:restriction}, $\CPP_k(D)\subseteq \mathrm{MLP}(\varrho_1\to\varrho_1\to\varrho_k;D)$. For $L\ge3$, inserting ReLU layers before the final layer as in \eqref{eq:network-inclusions} gives $\mathrm{MLP}(\varrho_1\to\varrho_1\to\varrho_k;D) \subseteq\mathcal M^+_{L,k}(D)$. The reverse inclusion follows from \eqref{eq:fixed-final-inclusions}, proving \eqref{eq:fixed-final-cpp}.

For $d\ge2$, it remains to prove the strict inclusions
\begin{align*}
	\mathcal M^+_{1,k}(D)\subsetneq\mathcal M^+_{2,k}(D)
	\subsetneq\mathcal M^+_{3,k}(D)=\CPP_k(D).
	\numberthis\label{eq:fixed-final-cpp-strict}
\end{align*}
Center coordinates at an interior point of $D$. Since $k\ge2$, every function in $\mathcal M^+_{1,k}(D)$ is $C^1$, whereas $\mathcal M^+_{2,k}(D)$ contains $\varrho_1(x_1)$. This proves the first strict inclusion.

For $d\ge3$, the second strict inclusion follows from Corollary~\ref{cor:positive-two-global}, since $\mathcal M^+_{2,k}(D)\subseteq\fnn^+_{2,k}(D)$ and $\CPP_k(D)\not\subseteq\fnn^+_{2,k}(D)$.

For $d=2$, take $q(x_1,x_2)=\max\{0,x_1,x_2\}\in\CPP_k(D)$. Suppose $q=F\circ h$ on $D$, where $h_j(\bm x)=\varrho_1(\bm w_j\cdot\bm x+b_j)$ and $F$ is realized by a single $\varrho_k$ layer. Since $k\ge2$, $F$ is $C^1$. By the positive homogeneity of $q$ and the chain rule,
\begin{gather*}
q(\bm v)=\tau_{\bm 0}q(\bm v)
=\ell(\bm v)+\sum_{j:\,b_j=0}c_j\varrho_1(\bm w_j\cdot\bm v),
\qquad \bm v\in\R^2,\numberthis\label{eq:planar-tangent-obstruction}
\end{gather*}
where $c_j=\partial_jF(h(\bm 0))$ and $\ell$ is the linear contribution from the units with $b_j>0$. This would give $q\in\fnn^+_{1,1}(\R^2)$. However, $q$ is nondifferentiable at $(0,v_2)$ for $v_2<0$ and differentiable at $(0,v_2)$ for $v_2>0$. This contradicts the hyperplane property used in the proof of Proposition~\ref{prop:one-lower}.

\paragraph*{Proof of \eqref{eq:fixed-final-bounded} for $\PP_k(\overline\Omega)$.}
By Proposition~\ref{prop:bounded-step-upper},
\begin{gather*}
\PP_k(\overline\Omega)
\subseteq \mathrm{MLP}(\{\varrho_0,\varrho_1\}\to\varrho_k;\overline\Omega)
=\mathcal M^0_{2,k}(\overline\Omega).\numberthis\label{eq:fixed-final-bounded-upper}
\end{gather*}
For $L\ge2$, inserting ReLU layers before the final layer as in \eqref{eq:network-inclusions} gives $\mathcal M^0_{2,k}(\overline\Omega)\subseteq\mathcal M^0_{L,k}(\overline\Omega)$. Equation~\eqref{eq:fixed-final-inclusions} gives the reverse inclusion and completes the proof of \eqref{eq:fixed-final-bounded}. Since $\mathcal M^0_{1,k}(\overline\Omega)\subseteq\fnn^0_{1,k}(\overline\Omega)$, the one-layer lower bound in Proposition~\ref{prop:one-lower} gives $\mathcal M^0_{1,k}(\overline\Omega) \subsetneq\mathcal M^0_{2,k}(\overline\Omega)=\PP_k(\overline\Omega)$.

\paragraph*{Proof of \eqref{eq:fixed-final-global} for $\PP_k(\R^d)$.}
For $L\ge3$, the inputs to the final layer range over $\mathcal S_d$ by \eqref{eq:affine-pp-global-depth} and can be realized in parallel. Hence
\begin{align*}
 \mathcal M^0_{L,k}(\R^d)
 =\mathrm{MLP}(\{\varrho_0,\varrho_1\}\to\varrho_1\to\varrho_k;\R^d)
 =\operatorname{span}\{\varrho_k\circ z:z\in\mathcal S_d\}.
 \numberthis\label{eq:fixed-final-network-span}
\end{align*}
Lemma~\ref{lem:fixed-final-span} identifies the span in \eqref{eq:fixed-final-network-span} with $\mathcal S_{d,k}$ and gives its strict inclusion in $\PP_k(\R^d)$, proving \eqref{eq:fixed-final-global}.

It remains to determine the least stabilization depth. The discontinuous function $\bm x\mapsto\varrho_0(x_1)=\varrho_k(\varrho_0(x_1))$ gives $\mathcal M^0_{1,k}(\R^d)\subsetneq\mathcal M^0_{2,k}(\R^d)$, since every function in the one-layer class is continuous.

For $d\ge3$, write $\bm x=(t,\bm u)$ and set $q(\bm u)=\max\{0,u_1,u_2\}$. By \eqref{eq:fixed-final-cpp}, the function $t^{k-1}q(\bm u)$ belongs to $\mathcal M^+_{3,k}(\R^d)\subseteq\mathcal M^0_{3,k}(\R^d)$. In a two-layer realization, for each fixed $\bm u$ and all sufficiently large $t$, the inputs to the final layer have the form $a_jt+g_j(\bm u)$ with $a_j$ constant and $g_j\in\fnn^0_{1,1}(\R^{d-1})$. Indeed, every first-layer affine input with nonzero $t$-slope eventually has the sign of that slope. Comparing coefficients of $t^{k-1}$ gives
\begin{align*}
 q(\bm u)=k\sum_{j:a_j>0}c_j a_j^{k-1}g_j(\bm u),
 \numberthis\label{eq:fixed-final-ray-coefficient}
\end{align*}
where $c_j$ are the output weights. On the $(u_1,u_2)$-plane, \eqref{eq:fixed-final-ray-coefficient} would give a one-layer $\relu^0$/ReLU representation of $q$, contradicting the hyperplane property used in the proof of Proposition~\ref{prop:one-lower}. Hence the least stabilization depth is three for $d\ge3$.

For $d=2$, it remains to prove $\mathcal S_{2,k}\subseteq\mathcal M^0_{2,k}(\R^2)$. Since $\mathcal M^0_{2,k}(\R^2)$ is a vector space, it suffices to treat the two summands in \eqref{eq:stable-higher-degree-space} with $d=2$ separately. By \eqref{eq:pp-higher-final-power} with $d=2$ and degree $k-1$,
\begin{align*}
 \PP_{k-1}(\R^2)\subseteq\mathcal M^0_{2,k}(\R^2).
 \numberthis\label{eq:fixed-final-planar-lower-degree}
\end{align*}

For the summand $\CPP_k(\R^2)$, Theorem~\ref{lem:cpp-affine-max} reduces the proof to the generators $h^j$, where $h=\max\{0,\ell_1,\ell_2\}$ and $1\le j\le k$. For $j<k$, $h^j\in\PP_{k-1}(\R^2)$, so \eqref{eq:fixed-final-planar-lower-degree} applies. For $j=k$, \eqref{eq:planar-max-power} gives
\begin{align*}
h^k=\varrho_k\bigl(\ell_2+\varrho_1(\ell_1-\ell_2)\bigr)
\in\mathcal M^0_{2,k}(\R^2).
 \numberthis\label{eq:fixed-final-planar-max-power}
\end{align*}

For the second summand, apply \eqref{eq:pp-cell-decomposition} and refine the partition as in Appendix~\ref{app:cell-factorization}. Since \eqref{eq:fixed-final-planar-lower-degree} covers the lower-degree terms, it suffices to show, for each relative interior $Q$ of a generalized simplex, that
\begin{align*}
\sup_{\bm x\in Q}
\frac{|p(\bm x)|}{(1+\|\bm x\|_\infty)^{k-1}}<\infty \implies p\mathbf1_Q\in\mathcal M^0_{2,k}(\R^2),
 \numberthis\label{eq:fixed-final-planar-cell}
\end{align*}
where $p$ is homogeneous of degree $k$ in the affine coordinates of $Q$.

With $m$ and $n$ as in \eqref{eq:step-section-coordinates}, we have $m\ge1$ and $m+n=\dim Q+1\le3$. The pairs $(m,n)=(1,1)$ and $(1,2)$ give a ray and a two-dimensional cone, respectively. In affine coordinates centered at the vertex, $p(t\bm y)=t^k p(\bm y)$ for $\bm y\in Q$ and $t>0$. The growth bound in \eqref{eq:fixed-final-planar-cell} gives $p(t\bm y)=O(t^{k-1})$ as $t\to\infty$, so $p$ vanishes on $Q$.

The remaining cases are bounded cells ($n=0$) and half-strips ($(m,n)=(2,1)$). If $\ell$ is affine and bounded above on $Q$, choose $C>\max\{0,\sup_Q\ell\}$ and set $h=C-\varrho_1(C-\ell)$. With the violation count $V_Q$ from \eqref{eq:cell-violation-count}, we have
\begin{align*}
\varrho_k(\ell)\mathbf1_Q=\varrho_k(h-CV_Q).
 \numberthis\label{eq:fixed-final-cell-localization}
\end{align*}
Indeed, $h=\ell$ and $V_Q=0$ on $Q$, while $h\le C$ and $V_Q\ge1$ off $Q$.

If $Q$ is bounded, every affine $\ell$ is bounded above on $Q$. Lemma~\ref{lem:polynomial-evaluation} expresses $p$ as a linear combination of functions $\varrho_k(\ell)$, so \eqref{eq:fixed-final-cell-localization} proves \eqref{eq:fixed-final-planar-cell} for bounded $Q$.

Finally, write a half-strip as $Q=\{0<s<1,\ t>0\}$ in affine coordinates. The growth bound in \eqref{eq:fixed-final-planar-cell} gives $p=\sum_{b=0}^{k-1}c_b s^{k-b}t^b$, and \eqref{eq:fixed-final-cell-localization} with $\ell=s$ realizes $s^k\mathbf1_Q$. For the mixed terms, with $a,b\ge1$ and $a+b=k$, write
\begin{align*}
s^at^b\mathbf1_Q=w(s)^a\varrho_1(t)^b,\qquad
w(s)=s\mathbf1_{(0,1)}(s)
=\varrho_1(s)-\varrho_1(s-1)-1+\varrho_0(1-s).
 \numberthis\label{eq:fixed-final-half-strip-product}
\end{align*}
The product on the right in \eqref{eq:fixed-final-half-strip-product} is a polynomial of degree $k$ in the first-layer outputs, so Lemma~\ref{lem:polynomial-evaluation} realizes it in the final layer. This proves \eqref{eq:fixed-final-planar-cell} in the remaining case. Summing over the cells completes the proof for the second summand. Thus $\mathcal S_{2,k}=\mathcal M^0_{2,k}(\R^2)$, and the least stabilization depth is two.
\end{proof}

\printbibliography
\end{document}